\documentclass[11pt]{amsart}
\usepackage[dvipsnames]{xcolor}
\usepackage{graphicx}

\definecolor{QCbackground}{HTML}{F7F8F5}
\definecolor{QCborder}{HTML}{DFE6DF}

\usepackage{amsthm,amssymb,amsmath,amsfonts,mathrsfs,amscd,yfonts,stmaryrd}
\usepackage{url,tikz,enumitem,caption,stmaryrd,comment,mathrsfs,marginnote,tikz-cd,mathtools,pgfplots}
\usepackage{dcolumn,booktabs,lscape}
\usepackage[utf8]{inputenc}
\usepackage[T1]{fontenc}
\usepackage{libertine}
\usetikzlibrary{matrix,positioning,arrows,shapes,chains,calc,automata,backgrounds}
\usetikzlibrary{decorations.pathmorphing}
\usetikzlibrary{arrows,automata,positioning}
\usetikzlibrary{decorations.markings,positioning}
\usetikzlibrary{arrows.meta}
\usetikzlibrary{arrows,automata,positioning,arrows.meta,math,calc,trees,optics}
\usepackage{tgcursor}
\usetikzlibrary{decorations.pathmorphing}
\usetikzlibrary{arrows,automata,positioning}
\usetikzlibrary{calc}
\usepackage[backref]{hyperref}
\usepackage{framed}
\usepackage{rotating}
\usepackage[nameinlink]{cleveref}

\let\oldtocsection=\tocsection
\let\oldtocsubsection=\tocsubsection
\renewcommand{\tocsection}[2]{\vspace{-.3em}\hspace{0em}\oldtocsection{#1}{#2}}
\renewcommand{\tocsubsection}[2]{\vspace{-.3em}\hspace{2em}\oldtocsubsection{#1}{#2}}

\newlength{\proofmargin}
\DeclareMathOperator{\HH}{\mathrm{H}}

\DeclareMathOperator{\SL}{\mathrm{SL}}
\DeclareMathOperator{\GL}{\mathrm{GL}}

\DeclareMathOperator{\Nrd}{\mathrm{Nrd}}

\DeclareMathOperator{\Nm}{\mathrm{Nm}}
\DeclareMathOperator{\Tr}{\mathrm{Tr}}

\DeclareMathOperator{\Gal}{\mathrm{Gal}}
\DeclareMathOperator{\Hom}{\mathrm{Hom}}

\DeclareMathOperator{\rig}{\scriptstyle \mathrm{rig}}
\DeclareMathOperator{\M}{\mathrm{M}}

\providecommand{\HdR}{H_{\text{dR}}}   	      	

\DeclareMathOperator{\R}{\mathbb{R}}
\DeclareMathOperator{\Q}{\mathbb{Q}}
\DeclareMathOperator{\F}{\mathbb{F}}
\DeclareMathOperator{\Z}{\mathbb{Z}}
\DeclareMathOperator{\G}{\mathbb{G}}
\DeclareMathOperator{\A}{\mathbb{A}}
\DeclareMathOperator{\C}{\mathbb{C}}
\DeclareMathOperator{\PP}{\mathbb{P}}

\DeclareMathOperator{\cO}{\mathcal{O}}

\DeclareMathOperator{\ns}{\scriptstyle \mathrm{ns}}

\DeclareMathOperator{\lra}{\longrightarrow}

\DeclareMathOperator{\End}{\mathrm{End}}
\DeclareMathOperator{\Aut}{\mathrm{Aut}}
\DeclareMathOperator{\N}{\mathrm{N}}

\newtheorem{theorem}{Theorem}[section]
\newtheorem{prop}[theorem]{Proposition}

\newtheorem{lemma}[theorem]{Lemma}
\newtheorem{corollary}[theorem]{Corollary}
\newtheorem{definition}[theorem]{Definition}
\newtheorem{thmx}{Theorem}
\theoremstyle{remark}
\newtheorem{remark}[theorem]{Remark}
\newtheorem{example}[theorem]{Example}

\makeatletter
\renewenvironment{proof}[1][\proofname]%
{%
\par\pushQED{\qed}\normalfont\topsep6\p@\@plus6\p@\relax%
\begin{list}{}{\rightmargin=8pt\leftmargin=\proofmargin\labelwidth=0pt}%
  \item[\hskip\labelsep\bfseries#1\@addpunct{.}]\ignorespaces
}{%
\popQED\end{list}\@endpefalse%
}%
\makeatother

\title{Local heights on non-split Cartan modular curves}
\author{Jennifer S. Balakrishnan}
\address{Jennifer S. Balakrishnan,  Department of Mathematics  \&  Statistics,
Boston University, 665 Commonwealth Avenue, Boston, MA 02215, USA}
\author{J. Steffen M\"uller}
\address{J. Steffen M\"uller, Bernoulli Institute, University of Groningen, Nijenborgh 9, 9747
AG Groningen, The Netherlands}
\author{Jan Vonk}
\address{Jan Vonk, Mathematical Institute, Leiden University, Niels Bohrweg 1, 2333 CA Leiden, The Netherlands}

\begin{document}

\maketitle
\begin{abstract}
We prove that the modular curves $X_{\ns}^+(19)$ and $X_{\ns}^+(23)$ each have precisely seven rational points, and that $X_{\ns}^+(29)$ and $X_{\ns}^+(31)$ each have eight rational points, all of which are CM. The proof uses quadratic Chabauty, relying on an explicit determination of the local heights at the prime of bad reduction. For arbitrary prime levels $\N$, we establish an instance of the Jacquet--Langlands correspondence for non-split Cartan modular curves, identifying the cohomology of the supersingular components of a semistable model with subspaces of a certain quaternionic Brandt module. This yields an algorithm for computing the local heights at the bad prime in the family $X_{\ns}^+(\N)$. We describe how large language models were used to search for plane models suitable for the remaining $p$-adic computations and to optimise our earlier algorithms for quadratic Chabauty. 
\end{abstract}

\section{Introduction} 

Let $E/\Q$ be an elliptic curve, and $\N$ a prime number. Consider the mod $\N$ Galois representation
\[
\rho_{E,\N} : \mathrm{Gal}(\overline{\Q}/\Q) \ \longrightarrow \ \mathrm{Aut}_{\F_{\N}}(E[\N]) \simeq \mathrm{GL}_2(\F_{\N}). 
\]
Serre \cite{Ser72} proved that if $E$ does not have complex multiplication (CM), there exists a constant $c(E)$ with the property that $\rho_{E,\N}$ is surjective for all primes $\N > c(E)$. He asked whether this constant $c(E)$ can be taken independent of $E$. In the meantime, it has been conjectured by Sutherland~\cite[Conjecture~1.1]{Sut16} and Zywina~\cite[Conjecture~1.12]{Zyw15} that $c(E) = 37$ is sufficient\footnote{Alp\"oge and an anonymous collaborator \cite{Alp26} recently announced a
proof that $c(E)$ can be taken independent of $E$, and
\textcommabelow{T}urca\textcommabelow{s}~\cite{Tur26} proved that this is
true conditional on the weak Bombieri--Lang conjecture.
OpenAI~\cite{Ope26} announced a proof of the strong Bombieri--Lang
conjecture. Sutherland has independently validated \cite{Sut26a,Sut26b} the Lean formalisations of the
proofs of \cite{Alp26, Ope26}. These results do not give the bound $c(E) =
37$.}.

\par The classification of maximal subgroups $H \leq \GL_2(\F_{\N})$ reduces the uniformity problem to the determination of rational points on modular curves $X_H$. The work of Mazur, Serre, and Bilu--Parent--Rebolledo settles the Borel, exceptional, and split Cartan obstructions, respectively \cite{Maz78,Ser72,BP11,BPR13}. For a given bound $c(E)$, the only unresolved case is that of the normaliser of a non-split Cartan subgroup. Bajolet--Bilu--Matschke \cite{BBM21} proved that, for $7<\N<101$, every rational point of $X_{\ns}^+(\N)$ with integral $j$-invariant is CM, and Furio--Lombardo \cite{FL25} proved that the distinguished index $3$ subgroup of the non-split Cartan normaliser cannot occur as the mod-$\N$ image of an elliptic curve over $\Q$ for $\N>5$. For the first higher genus levels $\N = 13,17$, all rational points were determined with quadratic Chabauty in~\cite{BDMTV19,BDMTV23}. Here we treat the next four prime levels $\N = 19,23,29,31$ of genus $8,13,24,28$, respectively. 

For a discriminant $\Delta<0$ of class number one such that $\N$ is inert in the associated quadratic order, the theory of complex multiplication gives a rational point $P_{\Delta}$ on $X_{\ns}^+(\N)$. It is expected \cite[Conjecture~1.12]{Zyw15} that these should account for all rational points when $\N > 11$. 
\begin{thmx}
\label{thm:main-rational-points}
We have 
\[
\begin{aligned}
X_{\ns}^+(19)(\Q)
 &=\{P_{\Delta}:\Delta=-4,-7,-11,-16,-28,-43,-163\},\\
X_{\ns}^+(23)(\Q)
 &=\{P_{\Delta}:\Delta=-3,-4,-8,-12,-16,-27,-163\},\\
 X_{\ns}^+(29)(\Q)
  &=\{P_{\Delta}:\Delta=-3,-8,-11,-12,-19,-27,-43,-163\},\\
  X_{\ns}^+(31)(\Q) 
  &=\{P_{\Delta}:\Delta=-4,-7,-8,-16,-19,-28,-67,-163\}.
  \end{aligned}
\]
In particular, all of the rational points on each of these modular curves are CM points.
\end{thmx}

Leonhardt--Rendell~\cite{LR26} have given an algorithm for computing de Rham cohomology and the Hodge filtration directly in terms of modular forms, which they carried out for $\N = 19, 23, 29$. The determination of rational points on  $X_{\ns}^+(23)$ and $X_{\ns}^+(29)$ was also recently announced by Karabıyık using the equationless geometric quadratic Chabauty method developed in \cite{HLLMP26}. The authors of \cite{HLLMP26} also determined  $X_{\ns}^+(23)(\Q)$. Combined with previous work by various authors (see~\cite{RSZB}, in particular Section~4), Theorem~\ref{thm:main-rational-points} completes the classification of images of $\N$-adic Galois representations of elliptic curves over $\Q$ for $\N\in \{19,23,29,31\}$.

Our proof uses the method of quadratic Chabauty developed in \cite{BD18,BDMTV19,BDMTV23}. Our main contribution is an explicit determination, in terms of automorphic data, of the local height at the prime of bad reduction $\N$ for the family $X_{\ns}^+(\N)$. At level $\N=13$ \cite{BDMTV19}, this height vanishes, and at level $\N=17$ \cite{BDMTV23} it can be bypassed by a suitable choice of correspondence. For general $\N$, the formula of Betts--Dogra expresses the local height in terms of the dual graph of a semistable model, the action of the correspondence on its homology, and the diagonal block traces on the cohomology of its components. Determining these traces is the central problem addressed here.

After taking a finite ramified extension of $\Q_{\N}$, Edixhoven--Parent \cite[Thm.~3.5]{EP21} construct a semistable model of $X_{\ns}^+(\N)$ whose geometric special fibre has two ordinary components when $\N\equiv 1\pmod{4}$ and one when $\N\equiv 3 \pmod{4}$. These are quotients of the Igusa curve by a cyclic group of order $4$ and $2$, respectively. There is also one \emph{horizontal} component $C_E$ for each element of the set $\Sigma$ of supersingular isomorphism classes over $\overline{\F}_{\N}$, meeting each ordinary component in a single point, as depicted below.

\begin{center}
\begin{minipage}{.4\textwidth}
\centering
\begin{tikzpicture}[x=.9cm,y=.8cm,line cap=round,line join=round,
  every node/.style={font=\small}]
  \draw (0,1.55) .. controls (-.04,.5) and (-.04,-.5) .. (-.12,-1.35);
  \draw (1.8,1.55) .. controls (1.76,.5) and (1.86,-.5) .. (1.98,-1.35);
  \node[above] at (0,1.55) {$\mathrm{Ig}_1$};
  \node[above] at (1.8,1.55) {$\mathrm{Ig}_2$};
  \foreach \y/\lab in {1/E_1,.35/E_2,-1/E_s} {
    \draw (-.5,\y) .. controls (.35,{\y+.2}) and (1.65,{\y+.2}) .. (2.5,\y);
    \node[right] at (2.5,\y) {$C_{\lab}$};
  }
  \node at (.9,-.3) {$\vdots$};
  \node at (.9,-1.85) {$\N\equiv1\pmod4$};
\end{tikzpicture}
\end{minipage}\vspace{1.5cm} 
\begin{minipage}{.4\textwidth}
\centering
\begin{tikzpicture}[x=.9cm,y=.8cm,line cap=round,line join=round,
  every node/.style={font=\small}]
  \draw (.9,1.55) .. controls (.86,.5) and (.86,-.5) .. (1.02,-1.35);
  \node[above] at (.9,1.55) {$\mathrm{Ig}$};
  \foreach \y/\lab in {1/E_1,.35/E_2,-1/E_s} {
    \draw (-.5,\y) .. controls (.35,{\y+.2}) and (1.65,{\y+.2}) .. (2.5,\y);
    \node[right] at (2.5,\y) {$C_{\lab}$};
  }
  \node at (.4,-.3) {$\vdots$};
  \node at (.9,-1.85) {$\N\equiv3\pmod4$};
\end{tikzpicture}
\end{minipage}
\end{center}
\vspace{-1cm}
No moduli interpretation of this semistable model is known. For the minimal regular model, a moduli interpretation is given in \cite{LSV26}. For the semistable model we merely offer a partial weak interpretation at the level of cohomology of the horizontal components, using the notion of \emph{marked supersingular elliptic curves}. More precisely, for $E\in\Sigma$ over $\F_{\N^2}$ a \textit{marking} is an $\F_{\N}$-line in $\operatorname{Lie}(E)$. A refinement of the Deuring correspondence identifies marked isomorphism classes with the ideal classes of the quaternion order
\[
\cO \subset \End(E),
\]
of reduced discriminant $\N^2$ in the definite quaternion algebra ramified at $\N$ and $\infty$. Let $p \neq \N$ be a prime; then for each $E\in\Sigma$ we define a subspace $\mathcal V_E^+$ of the $\Q_p$-vector space on its marked isomorphism classes, obtained by removing a certain two-dimensional subspace and taking the Atkin--Lehner fixed part, see \S~\ref{subsec:horizontal-JL}.

\begin{thmx}[Horizontal Jacquet--Langlands]
\label{thm:intro-horizontal-JL}
There is a Hecke-equivariant isomorphism
\[
\bigoplus_{E\in\Sigma}\HH^1_{\rm et}(C_E,\Q_p)
\ \simeq\
\bigoplus_{E\in\Sigma}\mathcal V_E^+
\]
preserving the summands indexed by $\Sigma$.
\end{thmx}

The preservation of these summands is essential: the local height depends on the diagonal block trace at each component. Theorem~\ref{thm:intro-horizontal-JL} allows us to compute the horizontal contributions via Brandt matrices for $\cO$. Together with the classical ordinary and toric contributions, this yields an algorithm for the local height at $\N$, which makes the family $X_{\rm ns}^+(\N)$ amenable to explicit quadratic Chabauty.

\par For quadratic Chabauty, we also need suitable plane models and
efficient algorithms for iterated Coleman integration. We detail the search
methodology, which was aided by the use of large language models, in \S~\ref{subsec:planar-models}.
The algorithm we use to apply quadratic Chabauty is essentially
\cite[Algorithm~3.2]{BDMTV23}, and our implementation~\cite{qcmod-xnsplus} in
the computer algebra system {Magma}~\cite{BCP97} is
based on the implementation \cite{QCMod} of that algorithm.
We used various large language models to drastically improve the running
time of that code, and we list some of these improvements in
\S~\ref{subsec:improvements}.

\par \textbf{Outline. }We start in \S~\ref{sec:QC} with a brief summary of
the method of quadratic Chabauty as described in
\cite{Kim09,BD18,BDMTV19,BDMTV23,EL23}, including a discussion of the local
height at the Chabauty prime $p$ in \S~\ref{subsec:Coleman-int} and at
primes $\neq p$ in \S~\ref{subsec:BettsDogra}. We then move on to the  determination of the local height at $\N$ for the family of non-split Cartan modular curves $X_{\ns}^+(\N)$, in terms of automorphic data. After reviewing the construction of the semistable model by Edixhoven--Parent \cite{EP21} in \S\S~\ref{subsec:semistable-full}-\ref{subsec:semistable-ns}, we develop a concrete instance of the Jacquet--Langlands correspondence for non-split Cartan modular curves in \S\S~\ref{subsec:marked-deuring}-\ref{subsec:horizontal-JL}. It allows us to interpret the local height at $\N$ in terms of a certain non-maximal order $\cO$ in the definite quaternion algebra ramified at $\N$ and $\infty$. The concomitant algorithms are described in \S~\ref{sec:algolochts} and illustrated with explicit examples. Finally, we describe in \S~\ref{sec:algoqc} how previous algorithms of \cite{BDMTV23}, as well as the plane model that serves as its input, were optimised using large language models. The determination of $X_{\ns}^+(\N)(\Q)$ for $\N = 19,23,29,31$ appears in \S~\ref{subsec:main-thms}.

\par \textbf{Acknowledgements. } We thank Nils Bruin, Edgar Costa, Maarten Derickx, Netan Dogra, Stephan Elsenhans,
Sachi Hashimoto, Florian Hess, Eray Karabıyık, Timo Keller, Tim Kohl, Marius Leonhardt, Davide
Lombardo, Pierre Parent, Isabel Rendell, \'{E}lie Studnia, Andrew Sutherland, Kenji Terao, Jan
Tuitman, and Melanie Matchett Wood  for enlightening conversations.  JSB
was partially supported by NSF DMS-2502687, JSM by NWO grant OCENW.XL21.XL21.011, and JV by ERC Starting Grant 101076941 ‘GAGARIN’. 

\par \textbf{AI use disclosure. } Various large language models (Gemini 3.1 Pro, GPT-5.4 through GPT-6.3 Astra, Claude Opus 4.7 through 5.5, and Claude Fable 5.1 and 5.2) were used to find plane models suitable for Tuitman's algorithm and to profile various components of \texttt{QCMod}, leading to extensive optimisations of the existing implementation. The code produced by repeated iterations of this process is available at \cite{qcmod-xnsplus}. Large language models were used to proofread and edit the paper and to produce all tables, illustrations, and a visual user interface (available at  \cite{qcmod-xnsplus}), where various parameters in \texttt{QCMod} can be interactively controlled by the user. 

\begin{figure}[htbp]
  \centering
  \begin{minipage}{0.4\textwidth}
    \centering
    \begin{tikzpicture}
      \node[
        fill=QCbackground,
        draw=QCborder,
        line width=0.35pt,
        rounded corners=2pt,
        inner sep=3pt,
        outer sep=0pt
      ] {%
        \includegraphics[
          width=\dimexpr\linewidth-6pt\relax
        ]{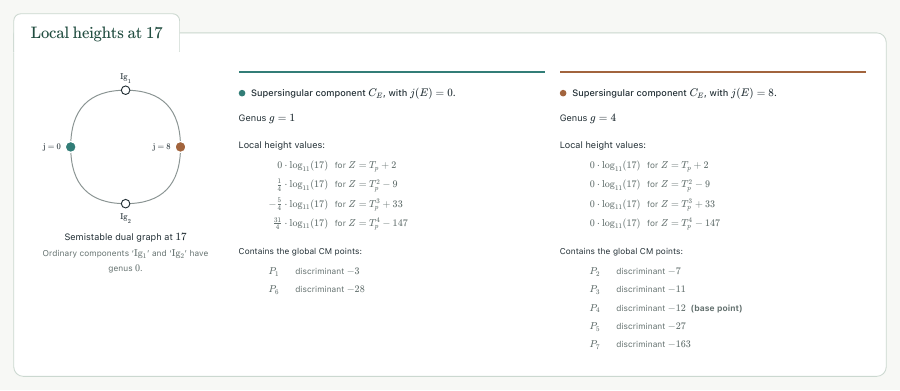}%
      };
    \end{tikzpicture}
  \end{minipage}
  \caption{Sample output from the user interface.}
  \label{fig:qcmod-interface}
\end{figure}

We further used AI tools to audit the precision analysis in \cite[\S 4]{BDMTV23} and its implementation in \cite{QCMod}, since the precision used in the present work is downstream of those bounds. This audit found a few inaccuracies in our prior precision work and made corrections and further improvements to reduce the possible precision loss, which we then verified (see also~\cite{BBHJM25}). For instance, the  computation of root-finding in the final step is now done more carefully using a recursion to separate roots. We checked that the validity of the computations in~\cite{BDMTV19,BDMTV23} is not affected by these changes. 

The theoretical results of this paper in Section~\ref{sec:local-heights} were obtained without AI usage.

\section{Quadratic Chabauty} 
\label{sec:QC}

We start by briefly discussing quadratic Chabauty and the accompanying
algorithms \cite{Kim09,BD18,BDMTV19,BDMTV23,EL23}. In this section,
$X$ will be a smooth, projective, geometrically irreducible curve over
$\Q$, of genus $g \geq 2$. We fix an auxiliary prime $p$ of good reduction
for $X$ and a branch $\log_p\colon \Q^\times_p\to \Q_p$ of the $p$-adic logarithm.

\subsection{Quadratic Chabauty functions}
\label{subsec:quad-Chab}
Let $J$ be the Jacobian of $X$ and fix a rational base point $b$ in $X(\Q)$. In the method of quadratic Chabauty, the Abel--Jacobi map $X \to J$ is lifted to a map
\begin{equation}
\label{eqn:lift-AJ}
j_b : X \lra T_Z,
\end{equation}
where $T_Z$ is a certain $\G_m$-torsor over $J$. This torsor is non-trivial over $J$, but is trivial when restricted to the image of the Abel--Jacobi map $X \hookrightarrow J$ associated to the choice of $b$. Concretely, this torsor is obtained from the Poincar\'e $\G_m$-torsor over $J \times J^{\vee}$ using any non-zero class
\begin{equation}
\label{eqn:NS}
Z \in \mathrm{Ker} \bigl(\mathrm{NS}(J) \lra \mathrm{NS}(X)\bigr).
\end{equation}
Under the canonical principal polarisation, such a class determines a Rosati-symmetric trace-zero homomorphism $f_Z\colon J\to J^\vee$. After translating $f_Z$ by an appropriate element of $J^\vee$, the pullback $T_Z$ of the Poincar\'e torsor along $(1,f_Z)\colon J\to J\times J^\vee$ can be arranged to be trivial on $X \subset J$. The trivialisation \eqref{eqn:lift-AJ} can be rigidified by spreading out the geometry over $\mathrm{Spec}(\Z)$, see \cite{EL23}. 

The lifted Abel--Jacobi map \eqref{eqn:lift-AJ} allows us to associate a Galois representation $A_Z(x)$ of $\Gal(\overline{\Q}/\!\Q)$ to any rational point $x$ in $X(\Q)$, by considering path torsors of the \'etale fundamental group of $T_Z$, see \cite[\S4.2]{BBBLMTV21}. These representations are \textit{mixed extensions}: their weight filtration has graded pieces 
\begin{equation}
\label{eqn:mixed-extension-graded-pieces}
 \mathrm{gr}_{-2}^W A_Z(x)=\Q_p(1),\qquad
 \mathrm{gr}_{-1}^W A_Z(x)=V\coloneqq\HH^1_{\mathrm{et}}(X_{\bar\Q},\Q_p)^\vee,\qquad
 \mathrm{gr}_0^W A_Z(x)=\Q_p.
\end{equation}
Nekov\'a\v{r}'s $p$-adic height \cite{Nek93} associates a $p$-adic number $h(x)$ to such mixed extensions, which depends bilinearly on the associated simple extensions in $H_f^1(\Q,V)$ and $H_f^1(\Q,V^\vee(1))$.
It depends on the choice of an id\`ele class character
$\chi=(\chi_q)_q\colon \A_{\Q}^\times/\Q^\times\to\Q_p$, which we normalise
so that $\chi_p$ restricts to $\log_p$ on $\Z_p^\times$. For $\ell\neq p$
the component $\chi_\ell$ is then unramified, with
$\chi_\ell(\ell)=-\log_p(\ell)$.
The $p$-adic height of this mixed extension has a local decomposition
\begin{equation}
\label{eqn:local-decomposition}
h(x) \ = \ h_{p}(x) \ + \ \sum_{\ell \neq p}h_{\ell}(x),
\end{equation}
in which only finitely many terms are non-zero and where $h_q$ is a
function $X(\Q_q)\to \Q_p$ for any prime number $q$. In short, the method of quadratic Chabauty consists of computing all the terms in this decomposition explicitly and solving the equation \eqref{eqn:local-decomposition}. More precisely, write $r=\mathrm{rk}\,J(\Q)$ and $\rho=\mathrm{rk}\,\mathrm{NS}(J)$. Suppose that $r=g$, the $p$-adic logarithm
\[
J(\Q)\otimes\Q_p \ \lra \ \HH^0(X_{\Q_p},\Omega^1)^\vee
\]
is an isomorphism, and $\rho>1$. Then one can extend $x\mapsto h(x)$ to a locally analytic function on $X(\Q_p)$, and any non-zero class $Z$ as in \eqref{eqn:NS} gives a locally analytic function 
\[
x\ \longmapsto \ h(x)-h_{p}(x)
\] 
which we call a \textit{quadratic Chabauty function}.
It takes finitely many possible values on $X(\Q)$, and has finite fibres,
see \cite[\S2.1--2.3]{BDMTV23}. 
Determining these finitely many possible values can be difficult and is
one of the primary objectives of this paper, for the family of modular
curves $X = X_{\ns}^+(\N)$. By~\eqref{eqn:local-decomposition}, it suffices
to find all values that the functions $h_{\ell}$ take on
$X(\Q_\ell)$, for all primes $\ell\ne p$. Since $h_{\ell}$ vanishes
identically at primes of good reduction, it suffices to consider $\ell=\N$.
More generally, using $\rho-1$ independent Néron--Severi classes, the resulting Chabauty--Kim set is finite whenever $r<g+\rho-1$, see \cite{BD18}.

\begin{remark}
The interpretation of the method of quadratic Chabauty in terms of the $\G_m$-torsor $T_Z$ is due to Edixhoven--Lido \cite{EL23}. See \cite{DRHS23} for its comparison with the method
  developed in~\cite{BD18, BDMTV19} and \cite{HLLMP26} for an equationless
  implementation and its application to $X_{\ns}^+(13)$.
  See~\cite{BMS25} for another approach to quadratic Chabauty via $p$-adic
  Arakelov theory.
\end{remark}

\begin{remark}
  The local and global height functions depend on the choice of
  $Z$. We suppress this dependency for ease of notation.
\end{remark}

\subsection{Local heights at $p$. }
\label{subsec:Coleman-int}
First consider the local height function at the prime $p$: 
\begin{equation}
\label{eqn:local-height-p}
h_{p} \ : \ X(\Q_{p}) \ \lra \ \Q_p.
\end{equation}
This function is analytic on each residue disk. The algorithms of
\cite{BDMTV19} compute it from the filtered F-isocrystal $\mathscr{F}_Z$
encoding the crystalline Dieudonn\'e module of $A_Z(x)$. Their
implementation in Magma is available in the \texttt{QCMod} package
maintained at \cite{QCMod} and is heavily based on Magma code of Tuitman
that implements the algorithms of~\cite{Tui16, Tui17, BT20} as well
as the earlier implementation~\cite{Cartan13} of quadratic Chabauty
accompanying~\cite{BDMTV19}.

The principal input of these algorithms is a certain planar equation
$Q(x,y)=0$ for the curve $X$. Here $Q \in\Z_{(p)}[x,y]$ is irreducible and monic in $y$, and the normalisation of the projective completion of this (possibly singular) plane curve is isomorphic to $X$. The map 
\[
x : X\ \lra \ \PP^1
\] 
defined by the $x$-coordinate plays a central role and is used to pull
back lifts of Frobenius needed for the computation of the iterated Coleman
integrals that describe the Frobenius structure on $\mathscr{F}_Z$. This
map must satisfy a number of technical conditions, see
\S~\ref{subsec:planar-models}.
Enough such affine equations are needed to cover every residue disk. 

Finding suitable plane models $Q$ as above can be difficult. For the family $X_{\ns}^+(\N)$, explicit projective models are available for prime levels $\N\leq 23$ in the LMFDB \cite{LMFDB}. These are not, in general, plane models. For $\N=19,23$, we searched for planar projections of the models of Mercuri--Schoof \cite{MS20} satisfying the required technical conditions. For $\N = 29$, we used Zywina's \texttt{Modular} package to compute a model via the canonical embedding in $\PP^{23}$ \cite[\S\S~3.5--3.6]{Zyw25}. We likewise computed the canonical model for $\N = 31$ in $\PP^{27}$ using the same techniques and checked that it agrees, up to a change of coordinates, with the model produced by \texttt{Modular}. Large language models were used to find suitable projections and coordinate changes. The resulting equations are readily checked; see \S~\ref{subsec:planar-models} for details.

\subsection{Local heights at $\ell \neq p$. }
\label{subsec:BettsDogra}

Now consider the local height function at primes $\ell \neq p$: 
\begin{equation}
\label{eqn:local-height-ell}
h_{\ell} \ : \ X(\Q_{\ell}) \ \lra \ \Q_p.
\end{equation}
The image of this map is always finite by Kim--Tamagawa \cite{KT}, and more recently Betts--Dogra \cite{BD} give a description of its image, which we now recall. The crucial ingredient is the value of the traces of $Z$ on the cohomology of the components of the special fibre of a semistable model.

\par We write $\Gamma$ for the dual graph of the special fibre of a split
semistable model, with vertices $V(\Gamma)$ and edges $E(\Gamma)$. It is a metrised graph with one vertex per irreducible component of the special fibre and one edge $e$ per node, isometric to an interval of length $v(a)$ where $e$ corresponds to a singularity with \'etale local equation $xy-a$, where the valuation is normalised by $v(\ell)=1$.

\par By the Picard--Lefschetz theorem \cite[Exp.~IX, Thm.~4.3 and Cor.~4.4]{SGA7I}, the \'etale cohomology of $X$ carries a canonical \emph{monodromy filtration}
\begin{equation}
\label{eqn:decomposition}
0 = \mathrm{Fil}_{-1}\HH^1 \subset 
    \mathrm{Fil}_0\HH^1    \subset 
    \mathrm{Fil}_1\HH^1    \subset 
\mathrm{Fil}_2\HH^1 = \HH^1_{\rm et}(X_{\bar\Q_{\ell}},\Q_p),
\end{equation}
with graded pieces
\[
\mathrm{gr}_0 \simeq \HH^1(\Gamma,\Q_p), 
\hspace{1cm} 
\mathrm{gr}_1 \simeq \displaystyle \bigoplus_{v \in V(\Gamma)}  \HH^1_{\rm et}(\bar{X}_v,\Q_p),
\hspace{1cm}
\mathrm{gr}_2 \simeq \HH_1(\Gamma,\Q_p)(-1)\,,
\]
where $\bar X_v$ is the smooth projective normalisation of the component of the special fibre corresponding to $v$. The correspondence $Z$ induces a linear map on the graded pieces of this cohomology, and for any vertex $v$ in $V(\Gamma)$ we write $\mathrm{Tr}_v(Z) = \mathrm{Tr}(\Pi_vZ\Pi_v)$, where $\Pi_v$ is the projection to the block $\HH^1_{\rm et}(\bar{X}_v,\Q_p)$.

\par The local height \eqref{eqn:local-height-ell} factors through the natural reduction map 
\[
\mathrm{red} : X(\Q_{\ell}) \lra \Gamma. 
\]
On the dual graph, the local height is a locally polynomial function, whose graph Laplacian $\nabla^2$ is described by Betts--Dogra \cite[Cor.~12.1.3]{BD}. We use the corrected formulation of \cite[Thm.~3.11]{BDHS26}.

\begin{theorem}\label{thm:BD}
Suppose that $Z$ represents a trace-zero endomorphism of $J$ fixed by the Rosati involution. There is a unique piecewise polynomial $f \colon \Gamma \to \R$ vanishing at the reduction of $b$, with
\begin{equation}
\label{eqn:BDformula}
\nabla^2(f) \;=\; 2\!\sum_{e\,\in\, E(\Gamma)} \frac{1}{\mathrm{len}(e)^2} \langle e,\, Z(\pi(e)) \rangle \cdot |ds_e| \;+\; \sum_{v\,\in\, V(\Gamma)} \mathrm{Tr}_v(Z) \cdot \delta_v.
\end{equation}
This locally polynomial function $f$ determines the local height function \eqref{eqn:local-height-ell} by
\[
h_{\ell}(x) \;=\; \chi_\ell(\ell)\cdot f(\mathrm{red}(x)) \;=\; -f(\mathrm{red}(x)) \cdot \log_p(\ell).
\]
\end{theorem}
Uniqueness holds since the kernel of the graph Laplacian $\nabla^2$ consists of constant functions, and $f$ is determined straightforwardly from $\nabla^2(f)$ in practice. The quantities in \eqref{eqn:BDformula} are defined as follows:
\begin{itemize}
\item $\mathrm{len}(e)$ is the length of the (unoriented) edge $e$ and $\langle \cdot, \cdot \rangle$ is the intersection length pairing on the free module $C_1(\Gamma, \Z)$ on oriented edges of $\Gamma$, with associated orthogonal projection 
\begin{equation}\label{E:pi}
  \pi \colon C_1(\Gamma, \Q)  \ \lra \  \HH_1(\Gamma, \Q)\,.
\end{equation}
\item $\mathrm{Tr}_v(Z)$ is the trace of the diagonal block $\Pi_vZ\Pi_v$
  on $\HH^1_{\rm et}(\bar{X}_v, \Q_p)$.
\item $|ds_e|$ is the unit length measure on the edge $e$, and $\delta_v$ is the Dirac measure on the vertex $v$.
\end{itemize}
A complete algorithm for $h_{\ell}$ when $X$ is hyperelliptic and $\ell\ne
2$ was given in~\cite{BDHS26}. 
For $X=X_0(N)^*$ and $N$ square-free, the authors of \cite{ADK} recently
showed how to
construct a nontrivial correspondence $Z$ such that $h_{\ell}$ vanishes
identically for $\ell\mid N$.
\section{Local heights for non-split Cartan curves} 
\label{sec:local-heights}

Let $\N>3$ be a prime. Consider the non-split Cartan modular curve $X
\coloneqq X_{\ns}^+(\N)$. In this section, we determine, in terms of automorphic data, the image of the local height function
\begin{equation}
\label{eqn:local-height-N}
h_{\N} \, : \, X(\Q_{\N}) \ \longrightarrow \ \Q_p
\end{equation}
described in \S~\ref{subsec:BettsDogra}.  The crucial ingredient is the value of the traces of Hecke operators on the cohomology of the components of the special fibre of the semistable model \cite{EP21}. The main result of this section is a non-split Cartan version of Jacquet--Langlands, which explains how the required traces of Hecke operators are computed by Brandt matrices for the special quaternion orders of level $\N^2$ of Pizer \cite{Piz80}.

\subsection{Semistable models of $X(\N)$. }
\label{subsec:semistable-full}
The starting point for determining a semistable model of a non-split Cartan modular curve is the semistable model of the full level curve $X(\N)$, see \cite[\S~2]{EP21}. Since we need sufficient control over the modular interpretation of the coordinates on the components in the special fibre, we record a few salient steps of the construction of Edixhoven--Parent.

\par Let $k=\overline{\F}_{\N}$ and $W=W(k)$. Fix a primitive $\N$-th root of unity $\zeta_{\N}$. Away from the cusps, the Katz--Mazur model is the coarse moduli space of elliptic curves equipped with a \textit{Drinfeld basis} of their $\N$-torsion, which is a homomorphism $\phi:(\Z/\N\Z)^2\to E[\N](S)$ such that
\[
E[\N]=\sum_{(a,b)\in(\Z/\N\Z)^2}[\phi(a,b)]
\]
as effective Cartier divisors on $E$, see \cite[\S3.1]{KM85}. Over $W[\zeta_{\N}]$, the normalisation of the
coarse full level $\N$ Katz--Mazur model is the disjoint union of components $X(\N)_i$ for $i\in\F_{\N}^{\times}$, on which the value of the Weil pairing of the Drinfeld basis is $\zeta_{\N}^{i}$. We write $X(\N)=X(\N)_1$. For any element $g\in\GL_2(\F_{\N})$, right translation of the Drinfeld basis gives an isomorphism 
\[
 r(g):X(\N)_i\xrightarrow{\ \sim\ }X(\N)_{i\det(g)}.
\]
Let $K$ be the fraction field of the complete DVR
\[
\cO_K \coloneqq W[\zeta_{\N},\pi]/\bigl(\pi^{\N+1}-(1-\zeta_{\N})\bigr).
\]
The special fibre of the Katz--Mazur model is the union of $\N+1$ Igusa curves $\mathrm{Ig}_a$, indexed by elements $a\in\PP^1(\F_{\N})$, and every $\mathrm{Ig}_a$ passes through every supersingular point \cite[Thm.~13.7.6,~13.8.4]{KM85}. 

\par Let $E/k$ be a supersingular elliptic curve, and let $\mathscr{E}/W\llbracket t\rrbracket$ be its universal deformation with a fixed identification of the special fibre with $E$. Choose a coordinate $z$ on its formal group. After passing to the full level deformation space, let $\phi:(\Z/\!\N\Z)^2\to\mathscr{E}[\N]$ be the universal Drinfeld basis and put
\[
\left\{
\begin{array}{lll}
x &\coloneqq& z\bigl(\phi(1,0)\bigr), \\
y &\coloneqq& z\bigl(\phi(0,1)\bigr).
\end{array}\right. \vspace{.2cm}
\]
In these coordinates, Katz--Mazur identify the completed deformation ring at the corresponding supersingular point with a ring of the form 
\[
W[\zeta_{\N}]\llbracket x,y \rrbracket /
 \bigl(x^{\N}y-xy^{\N}+g+(1-\zeta_{\N})f_1\bigr), \hspace{1cm} \mbox{where} \ \left\{ 
 \begin{array}{cll} g &\in& (x,y)^{\N+2}, \\
 f_1 &\in& W[\zeta_{\N}]\llbracket x,y \rrbracket^\times .
 \end{array}  \right.
\]
Modulo terms of degree $\geq \N+2$, its special fibre is locally a product of linear factors corresponding to the different Igusa branches $\mathrm{Ig}_a$, of the form
\[
y\prod_{a\in\F_{\N}}(x-ay)=x^{\N}y-xy^{\N}. 
\]
Edixhoven--Parent blow up all supersingular points, make the tame base change $\pi^{\N+1}=1-\zeta_{\N}$, and pass to the normalisation. After rescaling the formal parameter $z$ by an element of $k^\times$, it is calculated in \cite[Thm.~2.3 and \S2.2.1]{EP21} that the resulting exceptional component has coordinate functions 
\begin{equation}
\label{eqn:drinfeld-coordinates}
\left\{ 
\begin{array}{lll} 
\alpha &=& x/\pi, \\
\beta  &=& y/\pi,
\end{array}
\right.
\qquad \mbox{with} \qquad \alpha^{\N}\beta-\alpha\beta^{\N}=1.
\end{equation}
Let $D_E$ be the smooth completion of \eqref{eqn:drinfeld-coordinates}. This gives a semistable model 
whose dual graph is the complete bipartite graph on vertices of ordinary Igusa components $\mathrm{Ig}_a$ (labelled $\circ$, indexed by $a \in \PP^1(\F_{\N})$) and supersingular Drinfeld components $D_E/\Aut(E)$ (labelled $\bullet$, indexed by isomorphism classes of supersingular elliptic curves $E/k$).

\begin{center}
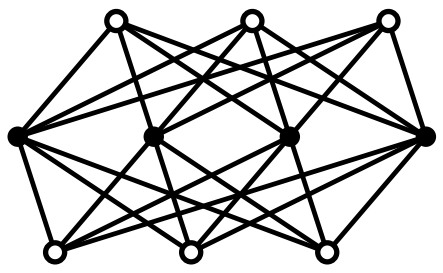

\begin{tikzpicture}[line cap=round,line join=round,scale=.45]
  \def\rowshift{.45}

  \foreach \x in {-2,0,2}
    \foreach \y in {-3,-1,1,3} {
      \draw[line width=.9pt]
        ({\x+\rowshift},1.7) to[bend right=0] (\y,0);
      \draw[line width=.9pt]
        ({\x-\rowshift},-1.7) to[bend right=0] (\y,0);
    }

  \foreach \x in {-2,0,2} {
    \draw[fill=white,line width=1pt]
      ({\x+\rowshift},1.7) circle (.14);
    \draw[fill=white,line width=1pt]
      ({\x-\rowshift},-1.7) circle (.14);
  }

  \foreach \x in {-3,-1,1,3}
    \fill (\x,0) circle (.15);
\end{tikzpicture}

\captionof{figure}{Dual graph for $X(\N)$, with ordinary vertices $\circ$ and supersingular vertices $\bullet$.}
\label{fig:full-level-dual-graph}
\end{center}

More generally, the coordinates may be chosen compatibly on the different components $X(\N)_i$ corresponding to the values of the Weil pairing, so the rigidified supersingular components are given by
\begin{equation}
\label{eqn:full-level-coordinates}
 D_{E,i}:\alpha^{\N}\beta-\alpha\beta^{\N}=i. 
\end{equation}
The relevant group actions on the semistable model can be explicitly described in these coordinates:
\begin{itemize}
\item The group $\mathrm{GL}_2(\F_{\N})$: This group acts naturally on the choice of Drinfeld basis, and an element $g=\left(\begin{smallmatrix}a&b\\c&d\end{smallmatrix}\right) \in \GL_2(\F_{\N})$ induces, for any $i \in \F_{\N}^{\times}$, an isomorphism 
\begin{equation}
\label{eqn:action-GL2}
r(g) \ : \ D_{E,i} \ \stackrel{\sim}{\lra} \ D_{E,i\det(g)}, \qquad  r(g)^*(\alpha,\beta) = (a\alpha+c\beta,b\alpha+d\beta).
\end{equation}
In particular, the subgroup $\SL_2(\F_{\N})$ induces an action on each component $D_{E,i}$. \medskip
\item The inertia group $I_{\N}$: The action of this group factors through a finite quotient $I_{\N} \to \F_{\N^2}^{\times}$, where an element $u \in \F_{\N^2}^{\times}$ induces isomorphisms in the coordinates \eqref{eqn:drinfeld-coordinates} given by
\begin{equation}
\label{eqn:action-I}
s(u) \ : \ D_{E,i} \ \stackrel{\sim}{\lra} \ D_{E,i\Nm(u^{-1})}, \qquad  s(u)^*(\alpha,\beta) = u^{-1}(\alpha,\beta).
\end{equation}
\end{itemize}
The actions of the groups $\GL_2(\F_{\N})$ and $I_{\N}$ commute.

\begin{remark}
The quotient of the components $D_{E,i}$ by the automorphism group $\mathrm{Aut}(E)$ is described in \cite[\S2.2.2]{EP21}. These automorphism quotients are made more explicit in the next subsection, in the case of non-split Cartan modular curves. 
\end{remark}

\subsection{Semistable models of $X_{\ns}^+(\N)$.} 
\label{subsec:semistable-ns}
From the semistable model for $X(\N)$, Edixhoven--Parent construct semistable models for various level structures containing $\Gamma(\N)$ by taking the quotient by the corresponding subgroup of $\mathrm{SL}_2(\F_{\N})$. We recall their results for the non-split Cartan curves.

Let $C_{\ns}\subset\GL_2(\F_{\N})$ be a non-split Cartan subgroup and let $C_{\ns}^+$ be its normaliser. Choose a generator $\lambda$ of $\mu_{\N+1}(\F_{\N^2})$. We choose the embedding $C_{\ns}\simeq\F_{\N^2}^{\times}$ so that the pair of vectors
\[
 \lambda\alpha+\lambda^{-1}\beta,
 \qquad
 \lambda^{-1}\alpha+\lambda\beta
\]
have respective eigenvalues $u^{\N}$ and $u$ under $u\in\F_{\N^2}^{\times}$, as in \cite[proof of Thm.~3.1]{EP21}. The determinant is then the norm. On the component $X(\N)$ with fixed Weil pairing, the relevant Cartan subgroup is
\[
C_{\ns}^1 \coloneqq C_{\ns}\cap\SL_2(\F_{\N})
=\mathrm{Ker} \bigl(\Nm_{\F_{\N^2}/\F_{\N}}:\F_{\N^2}^{\times} \to\F_{\N}^{\times}\bigr).
\]
In a basis over $\F_{\N^2}$ which diagonalises $C_{\ns}$, the group $C_{\ns}^1$ is contained in its normaliser inside $\SL_2(\F_{\N})$ with index $2$, and the quotient of this normaliser by $C_{\ns}^1$ is generated by any element of the form
\begin{equation}
\label{eqn:nonsplit-normaliser}
  w_r=\begin{pmatrix}0&r\\ r^{\N}&0\end{pmatrix}, \qquad \;r^{\N+1} = -1. 
\end{equation}
Edixhoven--Parent obtain a semistable model of $X_{\ns}^+(\N)$ by taking the quotient of the semistable model of $X(\N)$ by the normaliser of $C_{\ns}^1$. The special fibres at $\N$ are depicted in \cite[\S~3.4]{EP21}; their dual graphs are as follows:\\

\hspace{2cm}
\begin{minipage}{.3\textwidth}
\begin{center}
\begin{tikzpicture}[line cap=round,line join=round,scale=.45]
  \draw[line width=.9pt] (0,0) to[bend right=35] (-2.6,-.9);
  \draw[line width=.9pt] (0,0) to[bend left=35] ( 2.6,-.9);
  \draw[line width=.9pt] (0,0) to[bend right=23] (-1.6,-.9);
  \draw[line width=.9pt] (0,0) to[bend left=23] ( 1.6,-.9);
  
  \draw[line width=.9pt] (0,-1.8) to[bend left=35] (-2.6,-.9);
  \draw[line width=.9pt] (0,-1.8) to[bend right=35] ( 2.6,-.9);
  \draw[line width=.9pt] (0,-1.8) to[bend left=23] (-1.6,-.9);
  \draw[line width=.9pt] (0,-1.8) to[bend right=23] ( 1.6,-.9);
  \draw[fill=white, line width=1pt] (0,0) circle (.14);
  \draw[fill=white, line width=1pt] (0,-1.8) circle (.14);
  \fill (-2.6,-.9) circle (0.11);
  \fill (-1.6,-.9) circle (0.11);
  \fill ( 1.6,-.9) circle (0.11);
  \fill ( 2.6,-.9) circle (0.11);

\end{tikzpicture}\\
\vspace{.2cm}
$\N \equiv 1 \pmod 4$
\end{center}
\end{minipage} 
\hfill
\begin{minipage}{.3\textwidth}
\begin{center}
\begin{tikzpicture}[line cap=round,line join=round,scale=.45]

  \draw[line width=.9pt,draw=black] (0,-.4) to (-2.6,-1.8);
  \draw[line width=.9pt,draw=black] (0,-.4) to ( 2.6,-1.8);
  \draw[line width=.9pt,draw=black] (0,-.4) to (-1.6,.1);
  \draw[line width=.9pt,draw=black] (0,-.4) to ( 1.6,.1);
    
  \draw[fill=white, line width=1pt] (0,-.4) circle (.14);
  \fill (-2.6,-1.8) circle (0.11);
  \fill (-1.6,.1) circle (0.11);
  \fill ( 1.6,.1) circle (0.11);
  \fill ( 2.6,-1.8) circle (0.11);

\end{tikzpicture}\\
\vspace{.2cm}
$\N \equiv 3 \pmod 4$
\end{center}
\end{minipage}\hspace{2cm}
\\
\par \noindent Here, the description of the edges and vertices is as follows: 
\begin{itemize}
\item The \textit{ordinary} components (labelled $\circ$): There are precisely two when $\N \equiv 1 \pmod{4}$ and one when $\N \equiv 3 \pmod 4$. They are isomorphic to a quotient of the Igusa curve $\mathrm{Ig}(\N)$ by a cyclic group of order $4$ and $2$ respectively. If $g_1$ denotes the genus of $X_1(\N)$ and $g_0$ denotes the genus of $X_0(\N)$, the genus $g_{\circ}$ of the ordinary components is given by
\[
g_{\circ} = \left\{ 
\begin{array}{lll}
\lfloor (g_1 - g_0)/4 \rfloor - g_0 & \mbox{if} & \N \equiv 1 \pmod 4 \\
\phantom{\lfloor} (g_1 - g_0)/2 & \mbox{if} & \N \equiv 3 \pmod 4. \\
\end{array} \right.
\]
\item The \textit{supersingular} components (labelled $\bullet$): They are
  indexed by the set of isomorphism classes of supersingular elliptic
    curves $E / \overline{\F}_{\N}$. Define $c\coloneqq\lambda^2+\lambda^{-2}$. Before quotienting by the exceptional automorphisms of $E$, the component above $E$ is the smooth completion of
\begin{equation}
\label{eqn:rigidified-horizontal-eq}
 \widetilde C_E:Y^2=X(X^{(\N+1)/2}+b), \qquad \qquad b = (c^2-4)/4 \in \overline{\F}_{\N}^{\times}.
\end{equation}
The coordinates are obtained directly from \eqref{eqn:drinfeld-coordinates} using the explicit description of the action of $\SL_2(\F_{\N})$. With the above choice of Cartan embedding, consider the functions
\begin{equation}
\label{eqn:nonsplit-invariant-coordinates}
\begin{array}{lll}
 X &=& \bigl(\alpha^2+\beta^2+c\alpha\beta\bigr)^2,\\
 Y &=& \bigl(\alpha^2+\beta^2+c\alpha\beta\bigr)
 \left(\alpha^{\N+1}+\beta^{\N+1}+c(\alpha^{\N}\beta+\alpha\beta^{\N})/2\right).
\end{array}
\end{equation}
These functions generate the invariant function field of the normaliser quotient and satisfy \eqref{eqn:rigidified-horizontal-eq}. On the coarse modular curve, one further takes the quotient by
\[
 G_E\coloneqq\Aut(E)/\{\pm1\},
\]
so that $C_E=\widetilde C_E/G_E$. If $j(E)\neq1728$, then $C_E$ has an affine equation
\begin{equation}
\label{eqn:horizontal-eq}
 C_E:y^2=x\left(x^{(\N+1)/|\Aut(E)|}+a_E\right)
\end{equation}
for some $a_E\in\overline{\F}_{\N}^{\times}$, where
\[
\begin{array}{llll}
(x,y) &=& (X,Y)  & \mbox{when} \ j(E)\neq 0,1728, \\
(x,y) &=& (X^3,XY) & \mbox{when} \ j(E)=0.
\end{array}
\]
If $j(E)=1728$, the non-trivial element of $G_E$ is the hyperelliptic involution and $C_E\simeq\PP^1_k$.

\item The length of the edges is determined in \cite[Thm.~3.5]{EP21}: Any edge is adjacent to precisely one supersingular component $C_E$. The length of this edge (normalised by $v(\N)=1$) is equal to \\
\[
\begin{array}{rll}
2\cdot |\mathrm{Aut}(E)|/(\N^2-1) & \mbox{if} & \N\equiv 1 \pmod 4,\\[2pt]
|\mathrm{Aut}(E)|/(\N^2-1) & \mbox{if} & \N\equiv 3 \pmod 4.
\end{array}
\]
\end{itemize}

We will need the action of inertia on the horizontal components. Since the action of the inertia group $I_{\N}$ on full level changes the Weil pairing, we must use the Cartan normaliser to return to the chosen component, to make this action explicit on $X_{\ns}^+(\N)$. The following calculation makes this precise.

\begin{lemma}
\label{lem:horizontal-inertia}
The inertia action on $\widetilde{C}_E$ factors through
\begin{equation}
\label{eqn:AN-def}
 A_{\N}\coloneqq\F_{\N^2}^{\times}/\F_{\N}^{\times}.
\end{equation}
It commutes with $G_E$, and it is given explicitly in the coordinates \eqref{eqn:nonsplit-invariant-coordinates} by
\begin{equation}
\label{eqn:horizontal-inertia}
 [u]^*X=u^{2(\N-1)}X, \qquad [u]^*Y=u^{\N-1}Y.
\end{equation}
\begin{proof}
The action of inertia on full level factors through $\F_{\N^2}^{\times}$, a group which may be identified with the non-split Cartan subgroup $C_{\ns}$. For any $u\in\F_{\N^2}^{\times}$, we write $m_u$ for the corresponding matrix under this identification, so that $\det(m_u)=\Nm(u)=u^{\N+1}$. The action on the component $\widetilde{C}_E$ is therefore obtained by taking the Cartan normaliser quotient of the composite isomorphism
\[
D_{E,i} \ \xrightarrow{\,s(u)\,} \  D_{E,i\Nm(u^{-1})} \ \xrightarrow{\,r(m_u)\,} \ D_{E,i},
\]
where $r$ and $s$ are given in~\eqref{eqn:action-GL2} and~\eqref{eqn:action-I}, respectively. Now consider the factors appearing in the expressions for the invariant quotients of \eqref{eqn:nonsplit-invariant-coordinates}:
\[
\begin{array}{lll}
Q_1 & \coloneqq & \bigl(\alpha^2+\beta^2+c\alpha\beta\bigr) \\
Q_2 & \coloneqq & \left(\alpha^{\N+1}+\beta^{\N+1}+c(\alpha^{\N}\beta+\alpha\beta^{\N})/2\right) 
\end{array}
\]
so that $X=Q_1^2$ and $Y=Q_1Q_2$. A short calculation, using the expressions for the actions of $\GL_2(\F_{\N})$ and $I_{\N}$ given in \eqref{eqn:action-GL2} and \eqref{eqn:action-I} respectively, shows that the expressions for $Q_1$ and $Q_2$ transform via
\[
\left\{
\begin{array}{lll}
 r(m_u)^*Q_1 &=& \Nm(u)Q_1, \\
 r(m_u)^*Q_2 &=& \Nm(u)Q_2.
\end{array}\right.
\qquad \qquad 
\left\{
\begin{array}{llr}
 s(u)^*Q_1 &=& u^{-2}Q_1, \\
 s(u)^*Q_2 &=& \Nm(u)^{-1}Q_2.
\end{array}
\right. 
\]
The composite of these two expressions gives \eqref{eqn:horizontal-inertia}. The homomorphism $u\mapsto u^{\N-1}$ has kernel $\F_{\N}^{\times}$ and identifies $A_{\N}$ with $\mu_{\N+1}\subset\F_{\N^2}^{\times}$. The action of \eqref{eqn:horizontal-inertia} depends only on $[u]$. The claim about $G_E$ is verified directly. See also Edixhoven--Parent \cite[\S~3.2]{EP24}.
\end{proof}
\end{lemma}

\subsection{Marked supersingular elliptic curves}
\label{subsec:marked-deuring}

The Hecke algebra acts on the semistable model of $X_{\ns}^+(\N)$ but cannot be analysed directly due to the lack of a moduli interpretation. For the smooth part of the minimal regular model, a moduli interpretation in the style of Katz--Mazur appears in \cite{LSV26}. Unfortunately, for the semistable model this remains elusive for the supersingular components $C_E$, but we offer a ``moduli interpretation'' of sorts for its cohomology $\HH^1(C_E,\Q_p)$. It involves \textit{marked} supersingular elliptic curves. The main result of this subsection is a \textit{marked} refinement of the Deuring correspondence, for which we follow the paradigm of the categorical treatment of the unmarked version, see Voight \cite{Voi21}.

We start with the main definition. Let $k_0=\F_{\N^2}$ and $k=\overline{\F}_{\N}$. By \cite[Lem.~3.21]{BGJGP05}, every supersingular elliptic curve over $k$ has a model over $k_0$ whose $\N^2$-power Frobenius satisfies
\[
\mathrm{Fr}_{\N^2}=[-\N].
\]
All homomorphisms between them are defined over $k_0$, see \cite[\S2.3.7]{GL25}. We call these models \emph{normalised}. Let $\mathscr S$ be the category of normalised supersingular elliptic curves with homomorphisms of elliptic curves as morphisms, and let $\Sigma$ be the finite set of isomorphism classes.

\begin{definition}
A \emph{marked supersingular elliptic curve} is a pair $(E,t)$, where
$E\in\mathscr S$ and
\[
t\subset\operatorname{Lie}(E) \simeq \F_{\N^2}
\]
is an $\F_{\N}$-line. A \textit{morphism} $(E_1,t_1)\to(E_2,t_2)$ is a homomorphism of elliptic curves $f:E_1\to E_2$ satisfying $df(t_1)\subseteq t_2$. Denote the resulting category by $\mathscr S_\bullet$ and let $\Sigma_\bullet$ be its finite set of isomorphism classes.
\end{definition}

Fix a marked supersingular elliptic curve $(E_0,t_0)$ in $\mathscr{S}_{\bullet}$ and let
\begin{equation}
\label{eqn:marked-order}
\cO \coloneqq \mathrm{End}(E_0,t_0) \qquad \subset \qquad R \coloneqq \mathrm{End}(E_0).
\end{equation}
Then $R$ is a maximal order in the definite quaternion algebra $B=R\otimes\Q=B_{\N,\infty}$ ramified at $\N$ and $\infty$. Let $\mathfrak P\subset R$ be its unique two-sided ideal above $\N$. The action of $R$ on $\operatorname{Lie}(E_0)$ gives an identification
\[
R/\mathfrak P\simeq\F_{\N^2},
\]
see \cite[42.4.3--42.4.6]{Voi21}. Thus $\cO$ is the inverse image of $\F_{\N}\subset\F_{\N^2}$, so $\cO$ is the special order of reduced discriminant $\N^2$ studied by Pizer \cite{Piz80}. Equivalently, we have
\[
\cO = \{x \in R : \N \mid (x-\overline{x})^2 \}.
\]

The main result of this subsection is an enhancement, for marked supersingular elliptic curves, of the Deuring correspondence. For $A=R$ or $\cO$, let $\mathscr I(A)$ be the category of left $A$-modules which are locally free of rank one, with all $A$-linear maps as morphisms. By \cite[Main Thm.~16.6.1]{Voi21}, these are precisely the invertible left $A$-modules. We denote their set of isomorphism classes by $\mathrm{Cls}(A)$, represented by fractional left $A$-ideals.

\begin{theorem}
\label{thm:marked-deuring}
Let $(E_0,t_0)$ be a marked supersingular elliptic curve. For any $(E,t) \in \mathscr{S}_\bullet$, define
\begin{equation}
\label{eqn:marked-ideal}
\begin{array}{lrl}
 I_{(E,t)} & \coloneqq & \mathrm{Hom}\left((E,t), (E_0,t_0) \right) \\ 
 & = & \{ \phi\in\Hom_{k_0}(E,E_0):d\phi(t) \subseteq t_0 \}.
\end{array}
\end{equation}
Then $I_{(E,t)}$ is an invertible left $\cO$-module, and $(E,t) \longmapsto I_{(E,t)}$ defines an anti-equivalence
\begin{equation}
\label{eqn:categorical-marked-deuring}
 \mathcal{D}_{\bullet} \ :\ \mathscr{S}_{\bullet}^{\mathrm{op}}
 \xrightarrow{\ \sim\ }\mathscr{I}(\cO).
\end{equation}
Together with the natural forgetful map $\mathscr{S}_{\bullet}\to\mathscr{S}$ and extension of scalars $I\mapsto R\otimes_{\cO}I$, these anti-equivalences fit into a diagram which commutes up to a canonical natural isomorphism:
\begin{equation}
\label{eqn:categorical-deuring-square}
\begin{tikzcd}[column sep=4em,row sep=3em]
 \mathscr S_\bullet^{\mathrm{op}}
   \arrow[r,"\mathcal D_\bullet","\sim"']
   \arrow[d]
 & \mathscr I(\cO) \arrow[d] \\
 \mathscr S^{\mathrm{op}}
   \arrow[r,"\mathcal D","\sim"']
 & \mathscr I(R).
\end{tikzcd}
\end{equation}
\begin{proof}
Let $(E,t) \in \mathscr{S}_\bullet$, and define $J_E\coloneqq\Hom_{k_0}(E,E_0)$. Since all morphisms between normalised models are defined over $k_0$, the Deuring functor $E\mapsto J_E$ gives an anti-equivalence
\[
\mathcal{D}\colon \mathscr{S}^{\mathrm{op}} \xrightarrow{\ \sim\ } \mathscr{I}(R),
\]
by \cite[42.3.2]{Voi21}, after adjoining zero morphisms on both sides. Any element of $J_E$ induces a morphism on Lie algebras. Localising at $\N$ and choosing a generator of the $R_{\N}$-module $(J_E)_{\N}$, reduction of this map is the orientation $R/\mathfrak P\simeq k_0$. Differentiation defines an $R$-linear map
\[
d:J_E \ \lra\ \Hom_{k_0}\bigl( \mathrm{Lie}(E),\mathrm{Lie}(E_0)\bigr),
\]
where $R$ acts on the target through $R/\mathfrak P = k_0$. It therefore factors through
\begin{equation}
\label{eqn:differential-reduction}
J_E/\mathfrak P J_E\ \lra \Hom_{k_0}\bigl(\mathrm{Lie}(E),\mathrm{Lie}(E_0)\bigr).
\end{equation}
Since $J_E$ is locally free of rank one, the source is one-dimensional over $R/\mathfrak P\simeq k_0$. By \cite[42.2.28]{Voi21} there exists a separable isogeny $E\to E_0$, whose differential is non-zero. It follows that the map \eqref{eqn:differential-reduction} is a non-zero map of one-dimensional $k_0$-spaces, and thus an isomorphism. \medskip

Let $L_t$ be the one-dimensional $\F_{\N}$-subspace of the target of \eqref{eqn:differential-reduction} consisting of elements $\psi$ such that $\psi(t) \subseteq t_0$. Then $I_{(E,t)}$ is its inverse image in $J_E$, by definition. Since $\cO$ is the inverse image of $\F_{\N}$ under $R \to R/\mathfrak{P} \simeq k_0$, any $u \in J_E$ that maps to a generator of $L_t$ gives
\[
\left\{
\begin{array}{lll}
 (I_{(E,t)})_q &=& (J_E)_q\qquad \mbox{for all $q\neq\N$,}\\
 (I_{(E,t)})_{\N} &=& \cO_{\N}u.
 \end{array} \right.
\]
Therefore $I_{(E,t)}$ is locally free of rank one. If $f:(E,t)\to(E',t')$ is a morphism of marked supersingular elliptic curves, then precomposition sends $I_{(E',t')}$ into $I_{(E,t)}$. This defines a functor $\mathcal D_\bullet$. The maps
\[
R\otimes_{\cO}I_{(E,t)}\longrightarrow J_E,
\qquad r\otimes\phi\longmapsto r\phi,
\]
give the isomorphism in \eqref{eqn:categorical-deuring-square}. It remains to prove essential surjectivity and full faithfulness.

\begin{itemize}
\item \textit{Essential surjectivity.} Let $I$ be an invertible left $\cO$-module and put $J=R\otimes_{\cO}I$. Locally, $I_q\simeq\cO_q$, so the natural map $I\to J$ is injective and $J$ is an invertible left $R$-module. By \cite[Thm.~42.3.2]{Voi21}, we may choose a normalised supersingular curve $E$ such that $J \simeq J_E$. Write
\[
 I_{\N}=\cO_{\N}u\subset R_{\N}u=(J_E)_{\N}
\]
and let $t$ be the inverse image of $t_0$ under the isomorphism coming from $u$ via \eqref{eqn:differential-reduction}. This line is independent of $u$, since any generator differs by $\cO_{\N}^{\times}$, whose residue lies in $\F_{\N}^{\times}$. This gives $I \simeq I_{(E,t)}$.

\item \textit{Full faithfulness.} By extension of scalars, any $\cO$-linear map
\[
 I_{(E',t')}\longrightarrow I_{(E,t)}
\]
induces an $R$-linear map $J_{E'}\to J_E$, which is precomposition by a
unique homomorphism $f:E\to E'$ by the full faithfulness in
\cite[Thm.~42.3.2]{Voi21}, with the zero map corresponding to $f=0$.
Since the original map carries $I_{(E',t')}$ into $I_{(E,t)}$, choose
$\phi\in I_{(E',t')}$ with $d\phi\neq0$ using
\eqref{eqn:differential-reduction}. Then $(d\phi)^{-1}(t_0)=t'$, while
$\phi f\in I_{(E,t)}$ gives
\[
 d\phi\bigl(df(t)\bigr)\subseteq t_0.
\]
Consequently $df(t)\subseteq t'$, so $f$ is a morphism of marked supersingular elliptic curves. \qedhere
\end{itemize}
\end{proof}
\end{theorem}

\begin{corollary}
\label{cor:marked-deuring-classes}
Theorem~\ref{thm:marked-deuring} induces bijections $\Sigma_\bullet\simeq\mathrm{Cls}(\cO)$ and $\Sigma\simeq\mathrm{Cls}(R)$. Together with the maps forgetting the marking and ideal extension, they induce a commutative diagram
\begin{equation}
\label{eqn:integral-marked-deuring}
\begin{tikzcd}[column sep=large,row sep=large]
 \Z[\Sigma_\bullet] \arrow[r,"\sim"]
   \arrow[d]
 & \Z[\mathrm{Cls}(\cO)] \arrow[d] \\
 \Z[\Sigma] \arrow[r,"\sim"]
 & \Z[\mathrm{Cls}(R)].
\end{tikzcd}
\end{equation}
\begin{proof}
Pass to isomorphism classes in \eqref{eqn:categorical-deuring-square}, as in the classical Deuring correspondence \cite[42.3.7]{Voi21}.
\end{proof}
\end{corollary}

We call $\Z[\mathrm{Cls}(\cO)]$ the \textit{Brandt module} of $\cO$. It is equipped with the inner product
\[
\langle[\mathfrak{a}],[\mathfrak{b}]\rangle \coloneqq
\frac{1}{2}\#\{x \in B^\times : \mathfrak{a}x = \mathfrak{b}\}.
\]
The natural Hecke and $A_{\N}$-actions on $\Z[\Sigma_\bullet]$ transfer under Corollary~\ref{cor:marked-deuring-classes} to the Brandt module as follows:
\begin{itemize}
\item \textit{Hecke operators.}
For each prime $\ell\neq\N$, define the $\ell$-th Hecke operator on $\Z[\Sigma_\bullet]$ by 
\begin{equation}
\label{eqn:marked-hecke}
T_\ell[(E,t)] \ \coloneqq \sum_{C\subset E[\ell]}
\bigl[(E/C,\,df_C(t))\bigr],
\end{equation}
where $C$ runs over the cyclic subgroups of order $\ell$ and $f_C\colon E\to E/C$ is the quotient isogeny. On the Brandt module, the corresponding operator $t_{\ell}$ is given by
\begin{equation}
\label{eqn:brandt-operator}
t_{\ell}[\mathfrak{a}] \;\coloneqq\!\!\!\!
\sum_{\substack{\mathfrak{b}\,\subset\,\mathfrak{a}\\
\mathrm{Nrd}(\mathfrak{b})=\ell\mathrm{Nrd}(\mathfrak{a})}}
\!\!\!\! [\mathfrak{b}]\,.
\end{equation}
Here $\Nrd(\mathfrak{a})$ is the positive generator of the fractional ideal generated by the reduced norms of elements of $\mathfrak{a}$. Indeed, precomposing by $f_C$ allows us to identify $I_{(E/C,df_C(t))}$ with a subideal of $I_{(E,t)}$ of relative norm $\ell$. (In fact, all such subideals arise in this way, see \cite[42.3.13]{Voi21}.)

\item \textit{The group $A_{\N}$.} An element $[\lambda]\in A_{\N}$, represented by $\lambda\in k_0^\times$, acts on markings by
\[
[\lambda]\cdot[(E,t)]=[(E,\lambda t)].
\]
Using the canonical identification
\[
A_{\N}=\F_{\N^2}^{\times}/\F_{\N}^{\times}
=(R/\mathfrak P)^\times/(\cO/\mathfrak P)^\times,
\]
this translates to multiplication by an invertible two-sided $\cO$-ideal:
\[
[\lambda]\cdot[\mathfrak a]=[J_{\lambda^{-1}}\mathfrak a],
\qquad \mbox{where} \qquad
J_\lambda\coloneqq\{a\in R:a\bmod\mathfrak P
\in\lambda(\cO/\mathfrak P)\}.
\]
This follows from the local description of $I_{(E,t)}$ in the proof of Theorem~\ref{thm:marked-deuring}. Replacing $t$ by $\lambda t$ multiplies its defining residue line in \eqref{eqn:differential-reduction} by $\lambda^{-1}$, without changing the localisations away from $\N$. Thus the action depends only on $[\lambda]\in A_{\N}$.
\end{itemize}

Let $\varepsilon\in A_{\N}$ be the element of order $2$. Define the Atkin--Lehner operator \cite[Def.~9.5]{Piz80}
\[
w_{\N}[\mathfrak a]=-[J_{\varepsilon}\mathfrak a].
\]
The Hecke algebra generated by the operators $t_m$ commutes with the action of $A_{\N}$. Replacing $\cO$ by the maximal order $R$ turns \eqref{eqn:brandt-operator} into the classical Brandt matrices. Forgetting the marking is compatible with Hecke operators and with the trivial $A_{\N}$-action on $\Z[\Sigma]$. Thus the diagram \eqref{eqn:integral-marked-deuring} is equivariant for both actions, with $A_{\N}$ acting trivially on the bottom row.

\subsection{Horizontal Jacquet--Langlands}
\label{subsec:horizontal-JL}

The purpose of this subsection is to relate the Hecke modules of marked supersingular elliptic curves to the cohomology of the supersingular components
\begin{equation}
\label{eqn:direct-sum}
\bigoplus_{E\in\Sigma}\HH^1_{\rm et}(C_E,\Q_p). 
\end{equation}
The work of Edixhoven \cite{Edi89} exhibits similar components for the curve $X_0(\N^2)$ and refers to them as the \textit{horizontal} components, a terminology which we adopt for $X_{\ns}^+(\N)$ as well. As a consequence of Theorem \ref{thm:horizontal-JL}, Hecke traces on the summands of \eqref{eqn:direct-sum} can be computed in the Brandt module $\Z[\mathrm{Cls}(\cO)]$.

\par We first study the action of $A_{\N} =
\F_{\N^2}^{\times}/\F_{\N}^{\times}$ on the set of markings and determine
its characters to prove Lemma \ref{lem:horizontal-AN}, relating it to
horizontal cohomology, endowed with its natural $A_{\N}$-action coming from
inertia. Choose a fixed $E \in \Sigma$ and let $\widetilde{\mathscr{L}}_E$
be the set of its markings, i.e. the $\F_{\N}$-lines in $\mathrm{Lie}(E)$.
Then $\widetilde{\mathscr{L}}_E$ is an $A_{\N}$-torsor and the fibre of the
forgetful map $\Sigma_{\bullet} \to \Sigma$ is identified with
$\mathscr{L}_E = \widetilde{\mathscr{L}}_E/G_E$, where
\[
G_E \coloneqq \Aut(E)/\{\pm1\}.
\]

Define $\widetilde{\mathcal{V}}_E \subset \Q_p[\widetilde{\mathscr{L}}_E]$ to be the common kernel of the character augmentations of the trivial character and the quadratic character, and let $\widetilde{\mathcal{V}}_E^+$ be its Atkin--Lehner fixed subspace. Finally 
\[
\mathcal{V}_E^+ \coloneqq\bigl(\widetilde{\mathcal V}_E^+\bigr)^{G_E} \qquad \subseteq \qquad  \Q_p[\widetilde{\mathscr L}_E]^{G_E} \simeq \Q_p[\mathscr L_E].
\]
Here $G_E$ acts freely on $\widetilde{\mathscr L}_E$: it acts through $g\mapsto[dg]\in A_{\N}$, which is injective since $dg\notin\F_{\N}$ for $g\neq\pm1$. The isomorphism on the right is defined by sending $\sum_{g\in G_E}[gt]$ to the class of $t$.

\par The following lemma relates the space of markings $\mathcal{V}_E^+$ to the cohomology of the horizontal component $C_E$. Recall from \S~\ref{subsec:semistable-ns} that before taking the quotient by its exceptional automorphisms, the horizontal component associated to $E$ has affine equation
\begin{equation}
\label{eqn:horizontal-components}
\widetilde{C}_E \ :\ Y^2=X(X^{\frac{\N+1}{2}}+b), \qquad \qquad b \in \overline{\F}_{\N}^{\times}.
\end{equation}
The corresponding component of the coarse modular curve $X_{\ns}^+(\N)$ is $C_E = \widetilde{C}_E / G_E$. These curves come equipped with a canonical action of $A_{\N}$ provided by the action of the tame inertia, described in \S~\ref{subsec:semistable-ns}. This induces an action of $A_{\N}$ on cohomology by pullback along the automorphism described in \eqref{eqn:horizontal-inertia}.

\begin{lemma}
\label{lem:horizontal-AN}
There exist $A_{\N}$-equivariant isomorphisms
\[
\HH^1_{\rm et}(\widetilde{C}_E,\Q_p)\simeq \widetilde{\mathcal{V}}_E^+, \qquad \qquad \HH^1_{\rm et}(C_E,\Q_p)\simeq \mathcal{V}_E^+.
\]
\begin{proof}
For any integer $j$, define the character
\[
 \chi_j:A_{\N} \lra \mu_{\N+1} \subset \overline{\Q}_p^{\times},
 \qquad [u]\longmapsto u^{j(\N-1)}.
\]
Since $\widetilde{\mathscr{L}}_E$ is an $A_{\N}$-torsor, $\Q_p[\widetilde{\mathscr{L}}_E]$ is the regular representation of $A_{\N}$. The two augmentation kernels remove the trivial character and the quadratic character, while the Atkin--Lehner fixed part leaves the characters with odd index $j$. It follows that
\begin{equation}
\label{eqn:horizontal-characters}
 \widetilde{\mathcal V}_E^+\otimes\overline{\Q}_p
 \ \simeq \ 
 \bigoplus_{j\in J}\ \overline{\Q}_p(\chi_j), \qquad 
  J=\left\{ 1 \leq j \leq \N+1 :j\equiv 1\pmod2,\ j\neq \frac{\N+1}{2} \right\}.
\end{equation}
The structure of the $A_{\N}$-representation on horizontal cohomology is directly computed in the de Rham cohomology of the Teichm\"uller lift of \eqref{eqn:horizontal-components}, whose $A_{\N}$-action likewise has a Teichm\"uller lift given by \eqref{eqn:horizontal-inertia}. Put $g=\lfloor (\N+1)/4 \rfloor$. A basis of regular differentials on this curve is given by 
\[
 X^i\frac{dX}{Y},\qquad 0\leq i < g.
\]
By \eqref{eqn:horizontal-inertia}, $A_{\N}$ acts on the $i$-th differential through $\chi_{2i+1}$. By duality, we obtain the decomposition 
\[
 \HH^1_{\rm et}(\widetilde C_E,\Q_p)\otimes\overline{\Q}_p
 \simeq
 \bigoplus_{j\in J}\ \overline{\Q}_p(\chi_j).
\]
Comparing with \eqref{eqn:horizontal-characters} proves the first assertion over $\Q_p$ by semisimplicity. The second assertion follows by taking $G_E$-invariants, noting that the proof of \cite[Thm.~3.5]{EP21} shows the action of an element $h$ is
\[
h^*X = (dh)^4X, \qquad h^*Y = (dh)^2Y.
\]
Since $(dh)^{\N+1} = 1$, this agrees with the action of the element $[dh]^{-1}$ in $A_{\N}$. Since $h$ acts on the set of markings as $[dh]$, the invariants for the whole group $G_E$ on both sides coincide, as required. 
\end{proof}
\end{lemma}

To choose $A_{\N}$-isomorphisms as in Lemma \ref{lem:horizontal-AN} compatibly for the different $E$, we now study the effect on the horizontal components of an isogeny of degree $m$ coprime to $\N$:
\[
\phi : E_1 \lra E_2, \qquad \qquad \mbox{where} \ E_1,E_2 \in \Sigma. 
\]
Clearly, such an isogeny induces a non-zero linear map on Lie algebras and thus an isomorphism 
\begin{equation}
\label{eqn:iso-V}
V_{\phi} \ : \  \widetilde{\mathcal{V}}_{E_1}^+ \ \xrightarrow{\ \sim \ } \ \widetilde{\mathcal{V}}_{E_2}^+.
\end{equation}
There is also a corresponding isomorphism between horizontal components. The deformation functors of $E_i$, with identified special fibres, to Artinian local $W(k)$-algebras with residue field $k$ are represented
by $W(k)\llbracket t_i\rrbracket$. The subgroup $\ker(\phi)\subset E_1[m]$ lifts uniquely to every deformation, and the quotient by this lift gives an isomorphism of deformation functors.

Since the quotient by the full $m$-torsion is canonically identified with the original deformation via $[m]$, we see that $\phi^\vee$ induces the inverse.
Let
\[
 \gamma_\phi:k\llbracket t_2\rrbracket
 \xrightarrow{\ \sim\ }k\llbracket t_1\rrbracket
\]
denote the reduction of the resulting isomorphism of deformation rings. The construction extends to full level by sending $(P,Q)$ to $(\phi(P),\phi(Q))$. Since it preserves the supersingular centres, it lifts through the blow-up, base change and normalisation of \S~\ref{subsec:semistable-full}. Taking the Weil pairing to the $m$-th power induces
\[
 D_{\phi,i}:D_{E_1,i}\xrightarrow{\ \sim\ }D_{E_2,im}.
\]
Choose $u\in k_0^\times$ with $\Nm(u)=m^{-1}$. After taking the quotient by normaliser of  non-split Cartan, the composite with the map $r(m_u)$ gives an isomorphism of the corresponding horizontal components
\[
\widetilde{C}_\phi:\widetilde C_{E_1}
\xrightarrow{\ \sim\ }\widetilde C_{E_2}.
\]

This is independent of the choice of $u$, since two choices differ by an element of $C_{\ns}^1$, which acts trivially on the quotient.  The construction is functorial in $\phi$ and commutes with the action of $A_{\N}$. We define
\begin{equation}
\label{eqn:iso-H}
H_\phi :
\HH^1_{\rm et}(\widetilde C_{E_1},\Q_p)
\xrightarrow{\ \sim\ }
\HH^1_{\rm et}(\widetilde C_{E_2},\Q_p)
\end{equation} 
to be the inverse of the pullback map $\widetilde{C}_\phi^*$ on cohomology. In the special case where $\phi$ is an endomorphism, we make $H_{\phi}$ more explicit in the following lemma.

\begin{lemma}
\label{lem:horizontal-transport}
Let $E \in \Sigma$ and choose a parameter $t$ for its universal deformation functor 
\[
\mathrm{Def}(E) \simeq \mathrm{Spf}\ k\llbracket t \rrbracket.
\] 
Let $\phi\in\End(E)$ have degree $m$ prime to $\N$, and write $\lambda =
  d\phi\in \mathrm{Aut}_{k_0}(\mathrm{Lie}(E)) = k_0^{\times}$. We have 
\[
\gamma_{\phi}(t) \ \ \equiv \ \ \lambda^{1-\N}t \pmod{t^2}.
\]
The action of $\phi$ induces an automorphism of $\widetilde{C}_E$ given by 
\begin{equation}
\label{eqn:horizontal-transport}
\left\{
\begin{array}{lll}
X &\longmapsto & \lambda^{2(1-\N)}X, \\
Y &\longmapsto & \ \lambda^{1-\N}Y.
\end{array} \right.
\end{equation}
This automorphism commutes with the action of $A_{\N}$ and $G_E = \mathrm{Aut}(E)/\{\pm 1\}$.
\begin{proof}
The tangent space to the universal deformation can be canonically identified with 
\[
\HH^1(E,T_E) \simeq \mathrm{Lie}(E)\otimes_k \HH^1(E,\mathcal{O}_E) 
\simeq \mathrm{Lie}(E) \otimes_k \mathrm{Lie}(E^\vee).
\]
Taking the quotient by the isogeny $\phi:E\to E$, the induced map on the latter tensor product is equal to  $d\phi\otimes(d\phi^\vee)^{-1}$, see \cite[Prop.~3.3.2]{Edi89}. Since $\phi^\vee\phi=[m]$, we see that this map acts through the scalar $\lambda^2/m$, which is equal to $\lambda^{1-\N}$ since $\lambda^{\N+1}=m$. \medskip

For the second assertion, first consider the automorphism induced on components at full level: 
\[
D_{\phi,i} : D_{E,i} \stackrel{\, \sim \,}{\lra} \ D_{E,im}. 
\]
To analyse the induced automorphism of the horizontal component
  $\widetilde{C}_E$ of the quotient $X_{\ns}^+(\N)$, choose a scalar $u\in
  k_0^\times$ such that $\Nm(u)=m^{-1}$. As in the proof of Lemma
  \ref{lem:horizontal-inertia}, choose an identification $k_0^{\times} \simeq
  C_{\ns}$ and write $m_u$ for the matrix corresponding to $u$, so that
  $\det(m_u)=\Nm(u)=m^{-1}$. The induced automorphism of $\widetilde{C}_E$
  is obtained by taking the quotient of the composite isomorphism
\[
D_{E,i} \ \xrightarrow{\ D_{\phi,i}\ } \ D_{E,im}
\ \xrightarrow{\,r(m_u)\,} \ D_{E,i}.
\]
In the compatible coordinates of \eqref{eqn:full-level-coordinates}, the differential $d\phi=\lambda$ gives
\[
D_{\phi,i}^*(\alpha,\beta)=(\lambda\alpha,\lambda\beta).
\]
Indeed, the higher-order terms in the formal-group coordinate disappear after substituting $x=\pi\alpha$ and $y=\pi\beta$ and restricting to the exceptional component. This is the full-level calculation of \cite[\S~3.3]{Edi89}. Now consider the factors appearing in the invariant functions of \eqref{eqn:nonsplit-invariant-coordinates}, given by
\[
\begin{array}{lll}
Q_1 & \coloneqq & \bigl(\alpha^2+\beta^2+c\alpha\beta\bigr), \\
Q_2 & \coloneqq & \left(\alpha^{\N+1}+\beta^{\N+1}
       +c(\alpha^{\N}\beta+\alpha\beta^{\N})/2\right),
\end{array}
\]
so that $X=Q_1^2$ and $Y=Q_1Q_2$. Since $Q_1$ and $Q_2$ are homogeneous of degrees $2$ and $\N+1$, respectively, the two maps above act by
\[
\left\{
\begin{array}{lll}
 D_{\phi,i}^*Q_1 &=& \lambda^2Q_1, \\
 D_{\phi,i}^*Q_2 &=& \lambda^{\N+1}Q_2=mQ_2.
\end{array}\right.
\qquad \qquad
\left\{
\begin{array}{lll}
 r(m_u)^*Q_1 &=& \Nm(u)Q_1=m^{-1}Q_1, \\
 r(m_u)^*Q_2 &=& \Nm(u)Q_2=m^{-1}Q_2.
\end{array}
\right.
\]
The composition of these two maps sends $Q_1$ to $\lambda^{1-\N}Q_1$ and fixes $Q_2$. This gives \eqref{eqn:horizontal-transport} via the coordinate transformation \eqref{eqn:nonsplit-invariant-coordinates}.
Equivalently, the automorphism of $\widetilde{C}_E$ induced by $\phi$ is $[\lambda]^{-1}$ in the notation of \eqref{eqn:horizontal-inertia}, so the isomorphism $H_{\phi}$ defined in \eqref{eqn:iso-H} coincides with the action of $[\lambda] \in A_{\N}$ on cohomology. It therefore also commutes with $G_E$ and descends to the quotient curve $C_E$.
\end{proof}
\end{lemma}

Lemma~\ref{lem:horizontal-AN} gives an isomorphism at each supersingular curve $E$ separately. The following result chooses these isomorphisms compatibly across the different curves $E$, to obtain a global isomorphism that is compatible with Hecke actions. The isomorphism is constructed by transport along isogenies between the curves $E$, where the independence is proved by Lemma \ref{lem:horizontal-transport}.

\begin{theorem}
\label{thm:horizontal-JL}
There is a Hecke- and $A_{\N}$-equivariant isomorphism of graded vector spaces \medskip 
\begin{equation}
\label{eqn:horizontal-JL}
 \bigoplus_{E\in\Sigma}\HH^1_{\rm et}(C_E,\Q_p)
 \simeq \bigoplus_{E\in\Sigma} \ \mathcal{V}_E^+.
\end{equation}
\begin{proof}
Choose a fixed $E_0\in\Sigma$ and an $A_{\N}$-equivariant isomorphism
\[
\widetilde{\theta}_0:\HH^1_{\rm et}(\widetilde{C}_{E_0},\Q_p) \ \xrightarrow{\ \sim\ } \ \widetilde{\mathcal{V}}_{E_0}^+
\]
as in Lemma~\ref{lem:horizontal-AN}. For any other $E \in \Sigma$, we can find an isogeny $\phi : E_0 \to E$ of degree coprime to $\N$ by \cite[Cor.~42.2.28]{Voi21}, and there is a unique isomorphism $\widetilde{\theta}_E$ that makes the following diagram commute: 
\begin{equation}
\label{eqn:horizontal-JL-commutative}
\begin{tikzcd}[column sep=large,row sep=.7cm]
 \HH^1_{\rm et}(\widetilde{C}_{E_0},\Q_p) \arrow[r,"\widetilde{\theta}_0","\sim"']
   \arrow[d,"H_{\phi}"]
 & \widetilde{\mathcal{V}}_{E_0}^+ \arrow[d,"V_{\phi}"] \\
 \HH^1_{\rm et}(\widetilde{C}_{E},\Q_p) \arrow[r,"\widetilde{\theta}_E","\sim"']
 & \widetilde{\mathcal{V}}_{E}^+
\end{tikzcd}
\end{equation}
where the vertical arrows are the isomorphisms induced by the isogeny $\phi$ described in \eqref{eqn:iso-V} and \eqref{eqn:iso-H}. The vertical isomorphisms are $A_{\N}$-equivariant, so the same is true for $\widetilde{\theta}_E$. \medskip

\par The definition of the isomorphism $\widetilde{\theta}_E$ is independent of choices. To see why, note that from the construction of the isomorphisms \eqref{eqn:iso-V} and \eqref{eqn:iso-H}, any pair of composable isogenies $\phi_1, \phi_2$ gives identities
\[
H_{\phi_2 \circ \phi_1} = H_{\phi_2} \circ H_{\phi_1}, \qquad \qquad 
V_{\phi_2 \circ \phi_1} = V_{\phi_2} \circ V_{\phi_1}.
\]
Furthermore, note that if $m$ is any integer coprime to $\N$, the isomorphisms $H_{[m]}$ and $V_{[m]}$ are the identity. For $V_{[m]}$ this follows since multiplication by $m \in \F_{\N}^{\times}$ on the Lie algebra leaves any marking invariant. For $H_{[m]}$ it follows from Lemma \ref{lem:horizontal-transport} since $\lambda^{1-\N} = m^{1-\N} = 1$ in $k$. Consequently, we have 
\[
H_{\phi^{\vee}} = H_{\phi}^{-1}, \qquad \qquad V_{\phi^{\vee}} = V_{\phi}^{-1}. 
\]
Now let $\psi : E_0 \to E$ be any isogeny of degree coprime to $\N$, and
  consider the endomorphism $f \coloneqq \psi^{\vee} \circ \phi$. The corresponding isomorphisms $H_f$ and $V_f$ then satisfy the following identities:
\begin{equation}
\begin{array}{llllll}
H_f &=& H_{\psi}^{-1} \circ H_{\phi} &=& [df] & \in A_{\N} \\ 
V_f &=& V_{\psi}^{-1} \circ V_{\phi} &=& [df] & \in A_{\N}, \\ 
\end{array}
\end{equation} 
where $A_{\N}$ acts by pullback $u \mapsto [u]^*$ on cohomology. Here, the first identity follows from Lemma \ref{lem:horizontal-transport}, since $f$ induces the automorphism $[df]^{-1}$ of $\widetilde{C}_{E_0}$ and $H_f$ is the inverse of its pullback. The second identity is true by virtue of $f$ inducing the map $df$ on the set of markings. We obtain a commutative diagram
\begin{equation}
\label{eqn:independence-JL}
\begin{tikzcd}[column sep=large,row sep=large]
 \HH^1_{\rm et}(\widetilde{C}_{E_0},\Q_p)
   \arrow[r,"H_{\phi}"]
   \arrow[d,"\widetilde{\theta}_0"',"\wr"]
 & \HH^1_{\rm et}(\widetilde{C}_{E},\Q_p)
   \arrow[d,dotted]
 & \HH^1_{\rm et}(\widetilde{C}_{E_0},\Q_p)
   \arrow[l,"H_{\psi}"']
   \arrow[d,"\widetilde{\theta}_0","\wr"'] \\
 \widetilde{\mathcal{V}}_{E_0}^+
   \arrow[r,"V_{\phi}"']
 & \widetilde{\mathcal{V}}_{E}^+
 & \widetilde{\mathcal{V}}_{E_0}^+
   \arrow[l,"V_{\psi}"]
\end{tikzcd}
\end{equation}
The key point is that $\widetilde{\theta}_0$ is $A_{\N}$-equivariant, which implies by an elementary diagram chase that the unique isomorphisms $\widetilde{\theta}_E$ making the left, respectively right, square commutative, must coincide. Indeed, we have the following chain of identities:  
\[
\begin{array}{lllll}
V_{\psi} \, \widetilde{\theta}_0 \, H_{\psi}^{-1} &=& V_{\psi} \,\widetilde{\theta}_0 \, [df] \, H_{\phi}^{-1} & & \\ [2pt]
&=& V_{\psi} \, [df] \, \widetilde{\theta}_0 \, H_{\phi}^{-1} & & \\ [2pt]
&=& V_{\psi} \, V_f \, \widetilde{\theta}_0 \, H_{\phi}^{-1} &=& V_{\phi} \, \widetilde{\theta}_0 \, H_{\phi}^{-1}.
\end{array}
\]

This implies that the definition of $\widetilde{\theta}_E$ is independent of the choice of isogeny. We also see that for every isogeny $f:E\to E'$ of degree prime to $\N$, the resulting isomorphisms satisfy
\begin{equation}
\label{eqn:horizontal-JL-transport}
\widetilde\theta_{E'}H_f=V_f\widetilde\theta_E.
\end{equation}
Now consider the identity \eqref{eqn:horizontal-JL-transport} in the case where $f$ is an automorphism of $E$. By Lemma~\ref{lem:horizontal-transport}, $H_f$ is the action of $[df]\in A_{\N}$, whereas geometric pullback by $f$ is the action of $[df]^{-1}$. Since these two elements generate the same subgroup of $A_{\N}$, the isomorphism $\widetilde\theta_E$ identifies the $G_E$-invariant subspaces. It therefore induces an $A_{\N}$-equivariant isomorphism
\[
\theta_E:
\HH^1_{\rm et}(C_E,\Q_p) = \HH^1_{\rm et}(\widetilde C_E,\Q_p)^{G_E} 
\ \xrightarrow{\ \sim\ } \  
\bigl(\widetilde{\mathcal V}_E^+\bigr)^{G_E} = \mathcal V_E^+.
\]

It remains to prove Hecke equivariance. Let $\ell\neq\N$ be prime. On the rigidified horizontal components $\widetilde{C}_E$, the branch of the Hecke correspondence indexed by a cyclic subgroup $C\subset E[\ell]$ is induced by the quotient isogeny
\[
f_C:E\longrightarrow E/C.
\]
It thus acts by $H_{f_C}$ on horizontal cohomology and by $V_{f_C}$ on markings.

Applying \eqref{eqn:horizontal-JL-transport} to each $f_C$ and summing over $C$, we see that the isomorphisms $\widetilde\theta_E$ commute with the Hecke correspondence at $\ell$.  Since the correspondence is equivariant for the exceptional automorphism groups $G_E$, the same holds after passing to $G_E$-invariants, so $\bigoplus_E\theta_E$ is Hecke-equivariant.
\end{proof}
\end{theorem}

\section{Algorithms for local heights on $X_{\ns}^+(\N)$} 
\label{sec:algolochts}

In this section, we describe an algorithm to compute the local height
contribution at prime level $\N$ of any trace-zero Hecke correspondence $Z$ on $X_{\ns}^+(\N)$. We illustrate the algorithm with examples.
\subsection{Brandt modules. }
\label{subsec:brandt}

Recall that by Theorem~\ref{thm:BD} the computation of the local height
$h_{\N}$ with respect to a trace-zero Hecke correspondence $Z$ reduces to the
computation of the action of the correspondence on the dual graph of a
semistable model. The action on the edges is fairly straightforward, so it
remains to compute the
diagonal block traces of $Z$ on the cohomology of the
horizontal components $C_E$. Our horizontal Jacquet--Langlands
Theorem~\ref{thm:horizontal-JL} gives a Hecke-equivariant isomorphism
\[
\bigoplus_{E\in\Sigma}\HH^1_{\rm et}(C_E,\Q_p)
\ \simeq \ 
\bigoplus_{E\in\Sigma}\mathcal V_E^+
\]
respecting the summands indexed by $\Sigma$, where $\mathcal{V}_E^+$ is the
space of markings introduced in \S~\ref{subsec:marked-deuring}. 
We now make this algorithmic, by realising $\mathcal{V}_E^+$ in the Brandt
module $\Z[\mathrm{Cls}(\cO)]$ of the order $\cO$, so that
$\bigoplus_{E\in\Sigma}\mathcal V_E^+$ can be computed in the definite
quaternion algebra ramified at $\N$.

We first recall the classical Brandt matrices of a \textit{maximal} order $R$.

\subsubsection{The case of the maximal order $R$.}We first recall the classical construction, following Gross
\cite[\S~4-5]{Gro87}. The Brandt module $\M(R)\coloneqq\Z[\mathrm{Cls}(R)]$ has a degree map
\[
\deg:\M(R)\ \lra\ \Z, \qquad \sum_{\mathfrak a}n_{\mathfrak a}[\mathfrak a]
\ \longmapsto\ \sum_{\mathfrak a}n_{\mathfrak a}.
\]
Its kernel $\mathrm S(R)$ is stable under the Brandt operators $t_m$ of \eqref{eqn:brandt-operator}, with $\cO$ replaced by $R$. The degree-zero condition isolates the cuspidal part of the Brandt module, and the classical Jacquet--Langlands correspondence gives an isomorphism
\[
\mathrm S(R)\otimes\C \ \simeq \ S_2(\Gamma_0(\N))
\]
which is equivariant for the actions of prime-to-$\N$ Hecke operators, and the Atkin--Lehner involution. Magma \cite{BCP97} contains Kohel's Brandt module algorithms \cite{Koh01}. The function \texttt{BrandtModule(R)} constructs $\M(R)$ and \texttt{HeckeOperator} computes the matrices $t_m$.

\subsubsection{The case of the order $\cO$ of index $\N$.} For the order
$\cO$ of \eqref{eqn:marked-order} contained in $R$ with index $\N$, define
the Brandt module $\M(\cO)\coloneqq\Z[\mathrm{Cls}(\cO)]$. Extension of ideals gives a canonical map
\[
\varphi\ :\ \mathrm{Cls}(\cO)\ \lra\ \mathrm{Cls}(R)\ \simeq\ \Sigma.
\]
The ideal classes fall into two genera, distinguished by Pizer's genus character \cite[Prop.~5.1 and Def.~5.2]{Piz80}, defined on $\mathfrak{a}$ by choosing $x\in\mathfrak{a}$ with $\N\nmid\Nrd(x)/\Nrd(\mathfrak{a})$ and setting 
\begin{equation}
\label{eqn:brandt-genus-character}
\chi(\mathfrak{a}) \coloneqq \left(\frac{\Nrd(x)/\Nrd(\mathfrak{a})}{\N}\right).
\end{equation}
The sign $\chi(\mathfrak{a}) \in \{ \pm 1 \}$ is independent of the choice of $x$ and depends only on the ideal class of $\mathfrak{a}$. We record the degree in each genus by the map
\[
\deg^s:\M(\cO)\lra\Z^2,
\qquad
\sum_{\mathfrak a}n_{\mathfrak a}[\mathfrak a]
\longmapsto
\left(
\sum_{\chi(\mathfrak a)=1}n_{\mathfrak a},
\sum_{\chi(\mathfrak a)=-1}n_{\mathfrak a}
\right).
\]
For each $E\in\Sigma$, define
\[
\M_E(\cO)\coloneqq\Z[\varphi^{-1}(E)], \qquad \mathrm S_E(\cO) \coloneqq \ker\bigl(\deg^s|_{\M_E(\cO)}\bigr).
\]
These degree conditions are analogous to the cuspidal condition on $\M(R)$ and are imposed in each genus and each fibre of $\varphi$ separately. Note that this is stronger than imposing the degree-zero condition on the whole of $\M(\cO)$ and cuts out a sublattice of codimension $2|\Sigma|$. \medskip

\par The Atkin--Lehner operator $w_{\N}$ preserves each submodule $\M_E(\cO)$ as well as $\mathrm S_E(\cO)$. We denote the fixed part of Atkin--Lehner in $\mathrm S_E(\cO)$ by $\mathrm S_E^+(\cO)$ and thus have decompositions\\
\[
\mathrm S(\cO)\coloneqq\bigoplus_{E\in\Sigma}\mathrm S_E(\cO),
\qquad
\mathrm S^+(\cO)\coloneqq\bigoplus_{E\in\Sigma}\mathrm S_E^+(\cO).
\]

\begin{prop}
\label{prop:V+S+}
The marked Deuring correspondence in Theorem~\ref{thm:marked-deuring} induces isomorphisms
\begin{equation}
\label{eqn:marked-brandt-space}
\mathcal V_E^+
\ \simeq\
\mathrm S_E^+(\cO)\otimes\Q_p \hspace{2cm} \mbox{for each $E \in \Sigma$.}
\end{equation}
These isomorphisms are $A_{\N}$-equivariant, and their direct sum over $E$ in $\Sigma$ is Hecke-equivariant. 
\begin{proof}
Recall the description of the $A_{\N}$-action in \S~\ref{subsec:marked-deuring}, which gives
\[
\chi\bigl([u]\cdot[\mathfrak a]\bigr) = \left(\frac{\Nm(u)}{\N}\right)\chi(\mathfrak a).
\]
The factor on the right is the quadratic character of $A_{\N}$. Consequently, on each fibre of $\varphi$, the kernel of $\deg^s$ removes the trivial and quadratic characters after extension of scalars to $\Q_p$. Taking $w_{\N}$-invariants gives \eqref{eqn:marked-brandt-space}. The Hecke equivariance follows from Corollary~\ref{cor:marked-deuring-classes}.
\end{proof}
\end{prop}

\par For the computation, we construct $\M(\cO)$ using the Magma intrinsic \texttt{BrandtModule(O)}, group its ideal classes according to their extensions to $R$, and evaluate \eqref{eqn:brandt-genus-character}. The spaces $\mathrm S_E^+(\cO)$ are then obtained by imposing the two degree conditions and $w_{\N}v=v$, using
\texttt{AtkinLehnerOperator} for the latter. The direct sum $\mathrm S^+(\cO)$ is Hecke stable, although its individual summands need not be. Writing its Hecke matrices in a basis grouped by fibres over $\varphi: \mathrm{Cls}(\cO) \to \mathrm{Cls}(R)$ gives the diagonal block traces required by Theorem~\ref{thm:horizontal-JL}. This computation is implemented by \texttt{BrandtData} in \texttt{LocalHeights\_nsplus.m}.

\subsection{Algorithms and implementation}
\label{subsec:local-ht-algo}

The local height function is determined from its Laplacian, expressed in the formula \eqref{eqn:BDformula}. For non-split Cartan modular curves $X_{\rm ns}^+(\N)$, its terms fall into three arithmetic classes, discussed in turn below. We compute these terms and determine the local height for any trace-zero Hecke operator $Z$. It can also be used to compute correspondences whose local height function at $\N$ is the zero function. 

\par Recall the semistable model of $X_{\ns}^+(\N)$ and its dual graph from \S~\ref{subsec:semistable-ns}. We analyse the effect of Hecke operators $Z$ on the edges, ordinary vertices, and supersingular vertices separately:

    \subsubsection{Edges (toric part)}\label{S:toric}
For $\N \equiv 3\pmod4$, the dual graph
  is a tree, and these terms are trivial since the orthogonal projection
    $\pi$ from~\eqref{E:pi} is the zero map. For $\N \equiv 1 \pmod 4$, we have an isomorphism of Hecke modules
\[
 \HH_1(\Gamma,\Q_p) \ \simeq \ \Q_p[\Sigma]_0 \otimes \left(\frac{\cdot}{\N}\right),
\]
where $\Q_p[\Sigma]_0$ denotes the kernel of the degree map $\Q_p[\Sigma] \to \Q_p$, as discussed above in the context of the Brandt module for the maximal order $R$. The twist by the quadratic character $\left(\frac{\cdot}{\N}\right)$ records whether the two ordinary vertices are preserved or interchanged by the Hecke operator. The classical Brandt matrices $t_{\ell}$ compute Hecke operators $T_{\ell}$ for primes $\ell \neq \N$ by the rule 
\[
T_{\ell} = \left(\frac{\ell}{\N}\right) t_{\ell}.
\]
Using the edge lengths of \S~\ref{subsec:semistable-ns}, we compute $\pi(e)$ for all edges. The toric contribution for $Z$ is
\[
 \left(
  \frac{2}{\mathrm{len}(e)^2}
    \langle e,Z\pi(e)\rangle
 \right)_{e\in E(\Gamma)}.
\]
For $Z=T_\ell^r$, this vector is returned by \texttt{ToricVector(N,ell,r)}.

    \subsubsection{Ordinary vertices}\label{S:ordinary}
    
The ordinary cohomology is accounted for by the principal series factors in the new $w_{\N^2}=+1$ subspace of level $\N^2$. This follows from the modular decomposition \cite[\S~4.1]{DLF21} and the descriptions of the Igusa components in \cite[Thms.~3.5 and~4.4]{EP21}. By the standard description of local types and twists \cite[\S~2.2-2.3]{LW12}, these are the newforms
\[
 f=g\otimes\tau,  \qquad  g\in S_2(\Gamma_1(\N),\tau^{-2})^{\rm new}, \qquad \tau^2 \neq 1,
\]
with $w_{\N^2}f=f$, where $\tau$ is a Dirichlet character modulo $\N$. The quadratic twists have non-zero monodromy and contribute to the toric part instead. Let $\mathscr F_{\rm ord}$ contain one representative of each such Galois orbit.  Let $K_f$ be the coefficient field of $f$. Letting $Z = T_{\ell}^r$, the total ordinary cohomological trace is given by
\[
 c_r = 2\sum_{f\in\mathscr F_{\rm ord}} \Tr_{K_f/\Q}\bigl(a_\ell(f)^r\bigr), \qquad a_\ell(f)=\tau(\ell)a_\ell(g).
\] 
For $\N \equiv 1\pmod{4}$, the two diagonal traces are equal by inertia equivariance. An $\ell$-isogeny multiplies the Weil pairing by $\ell$, so $T_\ell$ exchanges the two ordinary components precisely when
$\left(\frac{\ell}{\N}\right)=-1$. Thus the ordinary vertex contributions are
\[
 \bigl(\mathrm{Tr}_v(T_\ell^r)\bigr)_{v\ {\rm ordinary}}
 =
 \begin{cases}
  (c_r),
    & \N\equiv3\pmod4,\\[2pt]
  (c_r/2,c_r/2),
    & \N\equiv1\pmod4,\quad \left(\frac{\ell}{\N}\right)^r=1,\\[2pt]
  (0,0),
    & \N\equiv1\pmod4,\quad \left(\frac{\ell}{\N}\right)^r=-1.
 \end{cases}
\]
The implementation identifies these factors using Magma's function \texttt{IsMinimalTwist}, retaining those whose returned lower level form has level $\N$ and whose twisting character has order greater than $2$. The resulting vector is returned by \texttt{OrdinaryVector(N,ell,r)}.

    \subsubsection{Supersingular vertices}\label{S:supersingular}
This is the main difficulty, which relies on our results of \S~\ref{sec:local-heights} and particularly
Theorem~\ref{thm:horizontal-JL}. To compute $Z$ on $S^+(\cO)$ via Proposition~\ref{prop:V+S+}, we use the methods outlined in \S~\ref{subsec:brandt}. For the application to local heights, we write the matrix of $Z$ in blocks indexed by $E\in\Sigma$. The trace of each diagonal block is the trace on $\HH^1(C_E,\Q_p)$. For $Z=T_\ell^r$, these traces are the output of \texttt{SupersingularVector(N,ell,r)}.

    \subsubsection{Main function}\label{S:main}
The three vectors for $Z=T_\ell^r$ are returned together by
\begin{verbatim}
LocalHeightVectors(N,ell,r);
\end{verbatim}
The supersingular blocks follow the intrinsic ordering of ideal classes of
$R$. Their dimensions, returned by \texttt{BrandtData}, determine their genera. 

\begin{example}
Taking $\N=29$ and $\ell=11$ gives an example with non-zero toric
  contribution:
\begin{verbatim}
> LocalHeightVectors(29,11,2);
(240 240 60 60 480 480)
(82 82)
(66 118 146)
\end{verbatim}
Here the entries correspond to six edges, two ordinary vertices, and three
supersingular vertices, respectively.
\end{example}

Let $Z$ be a trace-zero correspondence. By construction, the measure $\mu_Z$ on the
right-hand side of \eqref{eqn:BDformula} is then a combination of the three
vectors. We then solve
\[
\nabla^2(F_Z)=\mu_Z,\qquad F_Z(\mathrm{red}(b))=0.
\]
In practice, we need to integrate the constant edge densities twice and
solve a linear system. The local height is
\[
h_{\N,Z}(x)=-F_Z(\mathrm{red}(x))\log_p(\N).
\]

\subsubsection{Annihilating polynomials}\label{S:AnnPol}
For quadratic Chabauty, it is frequently useful to choose a non-zero endomorphism $Z=f(T_\ell)$ of trace zero for which the Laplacian in \eqref{eqn:BDformula} vanishes on the whole graph. Write
\[
f(x)=\sum_{r=0}^{g-1}a_rx^r.
\]
For each $r$, concatenate the toric, ordinary, and supersingular vectors for $T_\ell^r$. Arrange them as the columns of a matrix $C$. The vanishing conditions are then
\[
C(a_0,\ldots,a_{g-1})^{\mathsf t}=0.
\]
These are the constraints assembled by \texttt{LocalHeightConstraintMatrix}. For every resulting correspondence, Theorem~\ref{thm:BD} implies $h_{\N,Z}=0$. We retain only polynomials for which $f(T_\ell)\neq0$, i.e. we reduce all polynomials modulo the minimal polynomial of $T_\ell$.

\begin{example}\label{E:17}
For $\N=17$, an ad hoc computation of an annihilating polynomial appears in \cite[\S5.5]{BDMTV23}. We recover the polynomial
\[
 (x+1)(x^2+x-3)=2(x^3+x^2)-(x^3+2x+3)
\]
found there, which lies in the kernel spanned by
\begin{verbatim}
> AnnihilatingPolynomials(17,2,3);
[
    x^3 + x^2,
    x^3 + 2*x + 3
]
\end{verbatim}
  \end{example}
\subsection{Examples}
\label{subsec:examples} 
We illustrate the calculation at levels $\N=11,19,23,29$, and $31$. The first example is deliberately worked out in some detail. Although no non-trivial local height occurs at level $11$, it displays the quaternionic construction in a familiar and transparent case.

\begin{example}\label{E:N11}
When $\N = 11$, the curve $X_{\ns}(11)$ has genus $4$, and its quotient $X_{\ns}^+(11)$ has genus $1$ and potentially good reduction. Consider a maximal order $R$ in $B_{11,\infty}$ and its special suborder $\cO$ of index $11$. Pick generators $1,i,j,k$ satisfying $i^2=-11$, $j^2=-1$, and $ij=k$, and take

\[
R = \displaystyle \Big\langle 1,\ k, \ \frac{1+i}{2}, \ \phantom{11\,}
  \frac{j+k}{2} \Big\rangle\,,\qquad
\cO = \displaystyle \Big\langle 1,\ k, \ \frac{1+i}{2}, \ 11\,\frac{j + k}{2} \Big\rangle. 
\]

The Brandt module $\M(\cO)$ has rank $\#\mathrm{Cls}(\cO)=10$. For each ideal class, the following table gives the associated supersingular $j$-invariant, a $\Z$-basis for an ideal in the class, and the value of its genus character. See also the analogous tables of Pacetti--Tornar{\'\i}a \cite[Table~7.1]{PT07}.

\begin{center}
\small
\begin{tabular}{c|c|l|c}
\hline
$[\mathfrak a]$ & $j(E)$ & basis of $\mathfrak a$ & $\chi(\mathfrak a)$ \\
\hline
$[\mathfrak a_1]$ & $1728$ & $\langle\, 1,\ \tfrac{1}{2}(i-1),\ -k,\ \tfrac{1}{2}(11j+k) \,\rangle$ & $+1$ \\
$[\mathfrak a_2]$ & & $\langle\, 4,\ 2i-2,\ \tfrac{1}{2}(3i+1)-k,\ \tfrac{1}{2}(3i+3+11j+k) \,\rangle$ & $+1$ \\
$[\mathfrak a_3]$ & & $\langle\, 4,\ 2i-2,\ \tfrac{1}{2}(i+3)-k,\ \tfrac{1}{2}(i+1+11j+k) \,\rangle$ & $+1$ \\
$[\mathfrak a_6]$ & & $\langle\, 2,\ i-1,\ 1-k,\ \tfrac{1}{2}(i-1+11j+k) \,\rangle$ & $-1$ \\
$[\mathfrak a_7]$ & & $\langle\, 8,\ 4i-4,\ \tfrac{1}{2}(3i+9)-k,\ \tfrac{1}{2}(3i+11+11j+k) \,\rangle$ & $-1$ \\
$[\mathfrak a_8]$ & & $\langle\, 8,\ 4i-4,\ \tfrac{1}{2}(5i-1)-k,\ \tfrac{1}{2}(5i-3+11j+k) \,\rangle$ & $-1$ \\
\hline
$[\mathfrak a_4]$ & $0$ & $\langle\, 4,\ 2i-2,\ 1-k,\ \tfrac{1}{2}(i-1+11j+k) \,\rangle$ & $+1$ \\
$[\mathfrak a_5]$ & & $\langle\, 4,\ 2i-2,\ 3-k,\ \tfrac{1}{2}(3i-3+11j+k) \,\rangle$ & $+1$ \\
$[\mathfrak a_9]$ & & $\langle\, 2,\ i-1,\ \tfrac{1}{2}(i-1)-k,\ \tfrac{1}{2}(i+1+11j+k) \,\rangle$ & $-1$ \\
$[\mathfrak a_{10}]$ & & $\langle\, 2,\ i-1,\ \tfrac{1}{2}(i+1)-k,\ 1+\tfrac{1}{2}(11j+k) \,\rangle$ & $-1$ \\
\hline
\end{tabular}
\end{center}

The module $\mathrm S(\cO)$ has rank $6$, with blocks of ranks $4$ and $2$ corresponding to the curves $E_1$ and $E_2$ with $j(E_1)=1728$ and $j(E_2)=0$. With respect to the bases
\[
\begin{array}{lll}
\left\{ 
[\mathfrak a_1]-[\mathfrak a_3],\ [\mathfrak a_2]-[\mathfrak a_3],\ [\mathfrak a_6]-[\mathfrak a_8],\ [\mathfrak a_7]-[\mathfrak a_8]
\right\} & \mbox{for} & \mathrm S_{E_1}(\cO), \\
\left\{ [\mathfrak a_4]-[\mathfrak a_5],\ [\mathfrak a_9]-[\mathfrak a_{10}] \right\} & \mbox{for} & \mathrm S_{E_2}(\cO),
\end{array}
\]
the operators $t_2,t_3$, and $t_5$ on $\mathrm S(\cO)=\mathrm S_{E_1}(\cO)\oplus\mathrm S_{E_2}(\cO)$ are as follows:
\begin{center}
\scriptsize
$\displaystyle
t_2 \ = \
\left(
\begin{array}{cccc|cc}
0&0&1&0&0&0\\
0&0&0&1&0&0\\
1&0&0&0&0&0\\
0&1&0&0&0&0\\
\hline
0&0&0&0&0&0\\
0&0&0&0&0&0
\end{array}
\right)
\hspace{.5cm}
t_3 \ = \
\left(
\begin{array}{rrrr|rr}
2&0&0&0&0&0\\
0&2&0&0&0&0\\
0&0&2&0&0&0\\
0&0&0&2&0&0\\
\hline
0&0&0&0&-1&0\\
0&0&0&0&0&-1
\end{array}
\right)
\hspace{.5cm}
t_5 \ = \
\left(
\begin{array}{rrrr|rr}
1&0&0&0&0&0\\
0&1&0&0&0&0\\
0&0&1&0&0&0\\
0&0&0&1&0&0\\
\hline
0&0&0&0&-3&0\\
0&0&0&0&0&-3
\end{array}
\right)
$.
\end{center}
The Atkin--Lehner involution $w_{11}$ acts as $-1$ on $\mathrm S_{E_1}(\cO)$ and as $+1$ on $\mathrm S_{E_2}(\cO)$. The simultaneous eigensystems are those of the supercuspidal newforms of level $121$:
\begin{center}
\small
\begin{tabular}{c|l}
\href{https://www.lmfdb.org/ModularForm/GL2/Q/holomorphic/121/2/a/a/}{\texttt{121.2.a.a}}
 & $q-q^2+2q^3-q^4+q^5+O(q^6)$ \\
\href{https://www.lmfdb.org/ModularForm/GL2/Q/holomorphic/121/2/a/b/}{\texttt{121.2.a.b}}
 & $q-q^3-2q^4-3q^5+O(q^6)$ \\
\href{https://www.lmfdb.org/ModularForm/GL2/Q/holomorphic/121/2/a/c/}{\texttt{121.2.a.c}}
 & $q+q^2+2q^3-q^4+q^5+O(q^6)$
\end{tabular}
\end{center}
The middle form has CM by $\Q(\sqrt{-11})$ and is fixed by $w_{11}$. The other two are quadratic twists of one another and have $w_{11} = -1$. The fourth newform of level $121$, \href{https://www.lmfdb.org/ModularForm/GL2/Q/holomorphic/121/2/a/d/}{\texttt{121.2.a.d}}, does not occur in $\mathrm S(\cO)$ because it is the quadratic twist of the level $11$ newform and is not supercuspidal at $11$. Thus $\mathrm S^+(\cO)$ is the two-dimensional CM summand, in agreement with the genus of $X_{\ns}^+(11)$.
\end{example}

\begin{example}
When $\N = 19$, the curve $X_{\ns}(19)$ has genus $20$ and $X_{\ns}^+(19)$ has genus $8$. Since $19\equiv3\pmod4$, there is a single ordinary component. Pick generators of $B_{19,\infty}$ with $i^2=-19$, $j^2=-1$, and $ij=k$, take
\[
R = \displaystyle \Big\langle 1,\ k, \ \frac{1+i}{2}, \ \phantom{19\,
  }\frac{j+k}{2} \Big\rangle\,,\qquad 
\cO = \displaystyle \Big\langle 1,\ k, \ \frac{1+i}{2}, \ 19\, \frac{j + k}{2} \Big\rangle.
\]
There are two supersingular curves $E_1,E_2$, with corresponding components
\begin{itemize}
\item $j(E_1)=7$, with $C_{E_1}$ of genus $5$,
\item $j(E_2)=1728$, with $C_{E_2}$ of genus $0$.
\end{itemize}
The Brandt module $\M(\cO)$ has rank $30=20+10$. We suppress the ideal table and the explicit basis of $\mathrm S(\cO)$, whose two blocks have ranks $18$ and $8$, and record the traces relevant to $X_{\ns}^+(19)$.
\begin{center}
\small
\setlength{\tabcolsep}{3.5pt}
\begin{tabular}{l|rrrrrrrr}
 & $\mathrm{Tr}(\mathrm{id})$ & $\mathrm{Tr}(T_{13})$ & $\mathrm{Tr}(T_{13}^2)$ & $\mathrm{Tr}(T_{13}^3)$ & $\mathrm{Tr}(T_{13}^4)$ & $\mathrm{Tr}(T_{13}^5)$ & $\mathrm{Tr}(T_{13}^6)$ & $\mathrm{Tr}(T_{13}^7)$ \\ \hline
$\HH^1(C_{\rm ord},\Q_p)$ & 6 & 0 & 84 & $-222$ & 1764 & $-7770$ & 45258 & $-228438$ \\
$\HH^1(C_{E_1},\Q_p)$ & 10 & 0 & 40 & 0 & 360 & 0 & 3400 & 0 \\
$\HH^1(C_{E_2},\Q_p)$ & 0 & 0 & 0 & 0 & 0 & 0 & 0 & 0 \\ \hline
$\HH^1(X_{\ns}^+(19),\Q_p)$ & 16 & 0 & 124 & $-222$ & 2124 & $-7770$ & 48658 & $-228438$
\end{tabular}
\end{center}
The supersingular rows were computed on $\mathrm S^+(\cO)$, while the
ordinary row was obtained from the twists described in \S~\ref{S:ordinary}.
As an independent check, in this example one finds
\[
\HH^1(C_{\rm ord},\Q_p) \simeq V_g, \qquad \HH^1(C_{E_1},\Q_p) \simeq V_f \oplus V_h
\]
as Hecke modules. Here $V_f,V_g,V_h$ are the isotypic modular-symbol summands associated to the following newforms of level $19^2$ and weight two:
\begin{center}
\small
\begin{tabular}{c|l}
\href{https://www.lmfdb.org/ModularForm/GL2/Q/holomorphic/361/2/a/a/}{\texttt{361.2.a.a}}
 & $f=q-2q^4+O(q^5)$ \\
\href{https://www.lmfdb.org/ModularForm/GL2/Q/holomorphic/361/2/a/g/}{\texttt{361.2.a.g}}
 & $g=q+\alpha q^2+(\alpha^2+2\alpha-2)q^3+(\alpha^2-2)q^4+O(q^5)$ \\
\href{https://www.lmfdb.org/ModularForm/GL2/Q/holomorphic/361/2/a/i/}{\texttt{361.2.a.i}}
 & $h=q+\beta q^2-\beta q^3+(\beta^2-2)q^4+O(q^5)$
\end{tabular}
\end{center}
where $\alpha^3+3\alpha^2-3=0$ and $\beta^4-5\beta^2+5=0$. Computing the coefficient of $q^{13}$ by modular symbols recovers every entry in the table from the appropriate power traces. The fact that each of these three isotypic summands lies in a single geometric block is special to this example. In general, the Hecke and supersingular decompositions are transverse.

We next determine the local heights. The rational CM points specialise as follows:
\[
\begin{array}{ll}
\Delta=-7,-11,-16,-43 & \mbox{specialise to $C_{E_1}$},\\
\Delta=-4,-28,-163 & \mbox{specialise to $C_{E_2}$}.
\end{array}
\]
A computation with modular symbols shows that the trace-zero subspace generated by $T_{13}$ has dimension $7$, with basis
\[
 Z_i\coloneqq16T_{13}^i-\mathrm{Tr}\bigl(T_{13}^i\mid\HH^1(X_{\ns}^+(19),\Q_p)\bigr)\mathrm{Id},
 \qquad 1\leq i\leq7.
\]
The corresponding traces on $C_{E_1}$ are
\begin{center}
\small
\begin{tabular}{c|rrrrrrr}
 & $Z_1$ & $Z_2$ & $Z_3$ & $Z_4$ & $Z_5$ & $Z_6$ & $Z_7$ \\ \hline
$\mathrm{Tr}_{E_1}(Z_i)$ & 0 & $-600$ & 2220 & $-15480$ & 77700 & $-432180$ & 2284380
\end{tabular}
\end{center}
The graph is a tree. For $Z_i$, the vertex terms at $C_{E_1}$ and $C_{\rm ord}$ are opposite, and the term at $C_{E_2}$ vanishes. Thus the function $f_i$ of Theorem~\ref{thm:BD} is constant off the edge joining $C_{E_1}$ to $C_{\rm ord}$. This edge has length
\[
\operatorname{len}(e_{E_1})=\frac{|\operatorname{Aut}(E_1)|}{19^2-1}=\frac1{180}.
\]
With the sign convention of \eqref{eqn:BDformula}, we find that the slope from $C_{E_1}$ towards $C_{\rm ord}$ is $-\mathrm{Tr}_{E_1}(Z_i)$. If the base point $b$ specialises to $C_{E_1}$, then
\[
h_{19,Z_i}(x)=
\begin{cases}
0,&\text{if $x$ specialises to $C_{E_1}$},\\[2pt]
\dfrac{\mathrm{Tr}_{E_1}(Z_i)}{180}\log_p(19),
&\text{if $x$ specialises to $C_{E_2}$}.
\end{cases}
\]
Thus the seven jumps, in the order above, are
\[
\left(0,-\frac{10}{3},\frac{37}{3},-86,
      \frac{1295}{3},-2401,12691\right)\log_p(19).
\]
\end{example}

\begin{example}\label{E:N23}
Consider $\N=23$. The curve $X_{\ns}^+(23)$ has genus $13$. Its special fibre at $23$ has one ordinary component, of genus $5$, and three supersingular components corresponding to $j=1728,19,0$, of genera $0,6,2$, respectively. The dual graph has the following shape:
\begin{center}
\begin{tikzpicture}[
  x=1cm,y=1cm,line width=.7pt,
  every node/.style={font=\small},
  ordinary/.style={
    circle,draw=black,fill=white,inner sep=2pt},
  horizontal/.style={
    circle,draw=none,inner sep=1.5pt}
]
  \coordinate (O) at (0,0);
  \coordinate (C0) at (90:1.6);
  \coordinate (C19) at (210:1.6);
  \coordinate (C1728) at (330:1.6);

  \draw (O) -- (C0);
  \draw (O) -- (C19);
  \draw (O) -- (C1728);

  \node[ordinary] at (O) {};
  \node[above left=3pt,align=center] at (O)
       {$C_{\rm ord}$};
  \node[above right=3pt,align=center] at (O)
       {$g=5$};

  \node[horizontal,fill=teal!75!black] at (C0) {};
  \node[horizontal,fill=brown!80!black] at (C19) {};
  \node[horizontal,fill=blue!60!black] at (C1728) {};

  \node[above=3pt,align=center] at (C0)
       {$g=2$};
  \node[below left=3pt,align=center] at (C19)
       {$g=6$};
  \node[below right=3pt,align=center] at (C1728)
       {$g=0$};
\end{tikzpicture}
\end{center}
For $T_5$, the three parts of the calculation are again obtained independently. The graph is a tree, so its toric contribution vanishes. The ordinary and supersingular traces are
\begin{center}
\small
\setlength{\tabcolsep}{4pt}
\begin{tabular}{l|rrrrrrr}
 & $1$ & $T_5$ & $T_5^2$ & $T_5^3$ & $T_5^4$ & $T_5^5$ & $T_5^6$ \\ \hline
$\HH^1(C_{\rm ord},\Q_p)$ & 10 & $-14$ & 46 & $-104$ & 326 & $-914$ & 2824 \\
$\HH^1(C_E,\Q_p)$, $j(E)=1728$ & 0 & 0 & 0 & 0 & 0 & 0 & 0 \\
$\HH^1(C_E,\Q_p)$, $j(E)=19$ & 12 & 0 & 48 & 0 & 360 & 0 & 3312 \\
$\HH^1(C_E,\Q_p)$, $j(E)=0$ & 4 & 0 & 24 & 0 & 192 & 0 & 1824 \\ \hline
$\HH^1(X_{\ns}^+(23),\Q_p)$ & 26 & $-14$ & 118 & $-104$ & 878 & $-914$ & 7960
\end{tabular}
\end{center}
These data already produce annihilating correspondences of low degree. Indeed,
\begin{verbatim}
> AnnihilatingPolynomials(23,5,4);
[
    -x^4 + 9*x^2 + 2*x - 6,
    x^4 - 7*x^3 - 9*x^2 + 50*x + 6
]
\end{verbatim}
For either polynomial $f$ in this output, the correspondence $f(T_5)$ has trace zero on the full cohomology, all vertex traces vanish, and the local height at $23$ is identically zero.
\end{example}

\begin{example}\label{E:N29}
Consider $\N=29$. The curve $X_{\ns}^+(29)$ has genus $24$. The special fibre of the semistable model has the following dual graph, with the genus indicated at each vertex:
\begin{center}
\begin{tikzpicture}[
  x=1cm,y=1cm,line width=.7pt,
  every node/.style={font=\small},
  ordinary/.style={
    circle,draw=black,fill=white,inner sep=2pt},
  horizontal/.style={
    circle,draw=none,inner sep=1.5pt}
]
  \coordinate (L) at (-2,0);
  \coordinate (R) at ( 2,0);
  \coordinate (C0) at (0, 1.1);
  \coordinate (C2) at (0, 0);
  \coordinate (C25) at (0,-1.1);

  \draw (L) to[out=65,in=180] (C0)
            to[out=0,in=115] (R);
  \draw (L) -- (C2) -- (R);
  \draw (L) to[out=-65,in=180] (C25)
            to[out=0,in=-115] (R);

  \node[ordinary] at (L) {};
  \node[ordinary] at (R) {};
  \node[anchor=east,align=center] at (-2.2,0)
       {$C_{\rm ord}$\\$g=3$};
  \node[anchor=west,align=center] at ( 2.2,0)
       {$C_{\rm ord}$\\$g=3$};

  \node[horizontal,fill=teal!75!black] at (C0) {};
  \node[horizontal,fill=brown!80!black] at (C2) {};
  \node[horizontal,fill=blue!60!black] at (C25) {};
  \node[above=3pt] at (C0) {$g=2$};
  \node[above=3pt] at (C2) {$g=7$};
  \node[above=3pt] at (C25) {$g=7$};
\end{tikzpicture}
\end{center}
The horizontal components are indexed by their supersingular $j$-invariants. The two edges meeting the horizontal component (of genus $g=2$) corresponding to the elliptic curve $E$ with $j(E)=0$ have length $1/70$. The other four have length $1/210$.

The minimal polynomials of $T_{13}$ on the two-dimensional toric part and on the cohomology of each ordinary component are given by
\[
 m_{\rm tor}(t)=t^2+2t-7,
 \qquad m_{\rm ord}(t)=t^3-t^2-30t+43,
\]
respectively. On the $32$-dimensional supersingular cohomology, the minimal polynomial of $T_{13}$ has three irreducible factors of degrees $2,6,8$. The minimal polynomial on the full $\HH^1$ therefore has degree $21$. Requiring the toric action and all vertex traces to vanish as in \S~\ref{S:AnnPol} cuts out a $15$-dimensional space of trace-zero correspondences $Z$ with vanishing local height. The three examples of smallest degrees are $Z_i=q_i(T_{13})$, with
\[
\begin{aligned}
q_1(t)&=m_{\rm tor}(t)
 \bigl(61557t^4+150398t^3-620504t^2-6731991t-28014176\bigr),\\
q_2(t)&=m_{\rm tor}(t)
 \bigl(202t^5+125t^4-7318t^3+20t^2+25635t-16366\bigr),\\
q_3(t)&=m_{\rm tor}(t)
 \bigl(10t^6+89t^5-602t^4-2934t^3+9924t^2+6661t+9209\bigr).
\end{aligned}
\]
They annihilate the toric action, and all ordinary and supersingular vertex traces vanish. \end{example}

\begin{example}\label{E:N31}
Consider $\N=31$. The curve $X_{\ns}^+(31)$ has genus $28$.  Its special fibre at $31$ has one ordinary component, of genus $12$, and three supersingular components corresponding to $j=1728,2,4$, of genera $0,8,8$, respectively. The dual graph is a tree:
\begin{center}
\begin{tikzpicture}[
  x=1cm,y=1cm,line width=.7pt,
  every node/.style={font=\small},
  ordinary/.style={
    circle,draw=black,fill=white,inner sep=2pt},
  horizontal/.style={
    circle,draw=none,inner sep=1.5pt}
]
  \coordinate (O) at (0,0);
  \coordinate (C4) at (90:1.6);
  \coordinate (C2) at (210:1.6);
  \coordinate (C1728) at (330:1.6);

  \draw (O) -- (C4);
  \draw (O) -- (C2);
  \draw (O) -- (C1728);

  \node[ordinary] at (O) {};
  \node[above left=3pt,align=center] at (O)
       {$C_{\rm ord}$};
  \node[above right=3pt,align=center] at (O)
       {$g=12$};

  \node[horizontal,fill=teal!75!black] at (C4) {};
  \node[horizontal,fill=brown!80!black] at (C2) {};
  \node[horizontal,fill=blue!60!black] at (C1728) {};

  \node[above=3pt,align=center] at (C4)
       {$g=8$};
  \node[below left=3pt,align=center] at (C2)
       {$g=8$};
  \node[below right=3pt,align=center] at (C1728)
       {$g=0$};
\end{tikzpicture}
\end{center}
For $T_{13}$, the toric contribution therefore vanishes. The ordinary and supersingular traces are
\begin{center}
\small
\setlength{\tabcolsep}{4pt}
\begin{tabular}{l|rrrrrrr}
 & $1$ & $T_{13}$ & $T_{13}^2$ & $T_{13}^3$ & $T_{13}^4$ & $T_{13}^5$ & $T_{13}^6$ \\ \hline
$\HH^1(C_{\rm ord},\Q_p)$ & 24 & $-14$ & 234 & $-134$ & 3834 & $-2824$ & 79614 \\
$\HH^1(C_E,\Q_p)$, $j(E)=1728$ & 0 & 0 & 0 & 0 & 0 & 0 & 0 \\
$\HH^1(C_E,\Q_p)$, $j(E)=2$ & 16 & 0 & 256 & 0 & 7872 & 0 & 277824 \\
$\HH^1(C_E,\Q_p)$, $j(E)=4$ & 16 & 0 & 224 & 0 & 5216 & 0 & 129984 \\ \hline
$\HH^1(X_{\ns}^+(31),\Q_p)$ & 56 & $-14$ & 714 & $-134$ & 16922 & $-2824$ & 487422
\end{tabular}
\end{center}
The minimal polynomial of $T_{13}$ on the $24$-dimensional cohomology of the ordinary component has the irreducible factors $t^2-3t-9$, $t^2+2t-7$ and one of degree $8$; on the $32$-dimensional supersingular cohomology, it is irreducible of degree $16$. The minimal polynomial on the full $\HH^1$ is therefore squarefree of degree $28$. Imposing the condition that all vertex traces vanish as in \S~\ref{S:AnnPol} gives three independent conditions and cuts out a $25$-dimensional space of trace-zero correspondences $Z$ with vanishing local height. Its elements of degree at most $7$ in $T_{13}$ form a $5$-dimensional space, with basis $Z_i=q_i(T_{13})$, where
\[
\begin{aligned}
q_1(t)&=7t^3-67t,\\
q_2(t)&=t^4+31t^3-83t^2+23t+836,\\
q_3(t)&=t^5-24t^3+28t,\\
q_4(t)&=t^6+18t^5-68t^4+6t^3+1024t^2-9t-292,\\
q_5(t)&=t^7-30t^5+13t^3-9t.
\end{aligned}
\]
These are the correspondences used in \S~\ref{subsec:31}.
\end{example}

\section{Computing the rational points on $X_{\ns}^+(\N)$ for $\N\in
\{19,23,29,31\}$}
\label{sec:algoqc}
Let $\N\in\{19,23,29,31\}$ and write $X=X_{\ns}^+(\N)$ and $J=\operatorname{Jac}(X)$. These curves have
\[
\mathrm{rk}\,J(\Q) = \mathrm{rk}\,\mathrm{NS}(J) = g,
\]
where $g = g_{\N}$ is the genus of $X$; we have $g_{19}=8, g_{23}=13$,
$g_{29}=24$, and $g_{31}=28$. This follows from the modular decomposition according to Chen's isogeny and a computation of the analytic ranks of its factors, see \cite[\S~4.1]{DLF21} and \cite[Rmk.~3.7]{HLLMP26}. The condition that the $p$-adic logarithm
\[
\log\,:\,J(\Q)\otimes\Q_p \ \lra \ \HH^0(X_{\Q_p},\Omega^1)^\vee
\]
is an isomorphism is directly verified in our implementation.

\par In this section, we describe the plane models and the implementation
used to construct the quadratic Chabauty functions introduced in
\S~\ref{subsec:quad-Chab} and then discuss the computations that prove
Theorem~\ref{thm:main-rational-points}. The equations, coordinate maps, and 
code are available at \cite{qcmod-xnsplus}.

\subsection{Computing planar models}
\label{subsec:planar-models}
The algorithms of \cite{BDMTV19,BDMTV23} use Tuitman's computation of Frobenius and reduction in rigid cohomology \cite{Tui16,Tui17}. Their input is an irreducible polynomial
\[
  Q(x,y) \ \in \  \Z_{(p)}[x,y],
\]
which is monic in $y$ such that the projective closure of the affine plane curve $Y\colon Q(x,y)=0$ has normalisation $X$. The curve $Y$ may be singular. This algorithm has various technical hypotheses; see \cite[Assumption~3.10]{BDMTV23}. We say that $(Y,p)$ is a \textit{Tuitman pair} if these conditions are satisfied. Put $\Delta(x)=\mathrm{disc}_y(Q)$ and let $r_Q(x)$ be its square-free part. The finite \'etale cover used in the computation is
\[
x\,:\,\mathcal U=\operatorname{Spec} \bigl(\Z_p[x,y,1/r_Q(x)]/(Q)\bigr)
 \longrightarrow
 \mathcal V=\operatorname{Spec}\Z_p[x,1/r_Q(x)].
\]
The complexity of the algorithm computing the matrix of Frobenius and
relevant Coleman functions is $\widetilde{O}(p d_x^4 d_y^2 (n^2 + d_x d_y
n))$, see~\cite[Proposition~5.2]{BT20}, where $d_x=\deg_y(Q)$ is the degree
of $x$ and $d_y=\deg_x(Q)$, and $n$ is the desired $p$-adic precision.
Among various choices of affine plane model for the same projective  curve, one typically favours minimal $d_x$ and $d_y$.

\par Following \cite{BT20}, a residue disk in $X(\Q_p)$ is \emph{good} if
its reduction lies in $\mathcal U_{\F_p}$, which implies that its
$x$-coordinates are integral and $r_Q(x)$ is a $p$-adic unit. We call a
Tuitman pair $(Y,p)$ a \textit{unipatch} if every residue disk of $X(\Q_p)$ is good. A unipatch allows the calculation to be performed on one affine chart\footnote{The terminology is meant to evoke that a unipatch is often difficult to find, like a unicorn.}.

\par To find suitable Tuitman pairs for $\N \in\{19,23\}$ we started from the canonical models of Mercuri--Schoof \cite{MS20}. For Tuitman pairs for $\N = 29$, we computed the canonical model in $\PP^{23}$, which is given as the vanishing locus of 231 quadrics. To find a candidate model, we searched for a function $x$ of low degree, which we found from a pencil of canonical hyperplanes with a large common base divisor. For its pole divisor $D$, we searched Riemann--Roch spaces $L(mD)$ for a primitive second coordinate $y$, computed their minimal polynomials over $\Q(x)$ and retained those generating $\Q(X)$. We screened candidate models for small degrees in $x$ and $y$, small coefficients, and residue fields of small degree at infinity, which all affect the runtimes. For  $\N = 31$, we likewise first computed the canonical model in $\PP^{27}$, which is given by the vanishing locus of 325 quadrics, and searched for maps of low degree as pencils $|D|$ of effective divisors $D$ supported on CM points of small class number.

Since the gonalities of the modular curves guided the search for small degree $x$-maps, we record them here: 
\begin{lemma}\label{lem:gonality-xns}
The curves $X_{\ns}^+(19)$, $X_{\ns}^+(23)$, $X_{\ns}^+(29)$ and $X_{\ns}^+(31)$, of genus $8$, $13$, $24$ and $28$,
have $\Q$-gonality
\[
\begin{aligned}
 \mathrm{gon}_{\Q}\,X_{\ns}^+(19)&=5, &\qquad \mathrm{gon}_{\Q}\,X_{\ns}^+(23)&=7,\\
 \mathrm{gon}_{\Q}\,X_{\ns}^+(29)&=12, &\qquad \mathrm{gon}_{\Q}\,X_{\ns}^+(31)&=14 .
\end{aligned}
\]
\end{lemma}

\noindent \textbf{A unipatch for $\N=19$:} On the canonical model $X\subset\PP^7$ of degree $14$, we use a
pencil with base divisor of degree $9$, giving a map $x$ of degree $5$. Its pole divisor consists of an unramified quadratic point and an unramified cubic point. Searching $L(3D)$ as above gives a primitive coordinate $y$ whose monic equation has
\[
(\deg_x(Q),\deg_y(Q))=(15,5).
\]
At $p=7$, there are $13$ residue disks, all of which are good.

\noindent\textbf{A unipatch for $\N=23$:} On the canonical model $X\subset\PP^{12}$, we use a pencil with base divisor of degree $16$, giving a degree-$8$ map $x_0$.  Setting $x=1/(x_0-2)$ gives a pole divisor $D$ consisting of one unramified closed point of degree $8$. A primitive coordinate $y\in L(3D)$ gives a monic equation
with
\[
 (\deg_x Q,\deg_y Q)=(24,8).
\]
At $p=37$, all $31$ rational residue disks are good. 

\noindent \textbf{A two-patch cover for $\N=29$:}  For $\N=29$, we did initial computations with a candidate unipatch at $p = 13$, with $(\deg_x(Q),\deg_y(Q)) = (34, 17) $, for which every rational residue disk is good. Nevertheless, computing integral bases proved expensive, and we instead worked with two
Tuitman pairs $(Y_1,13)$ and $(Y_2,13)$ such that every residue disk of $X(\Q_{13})$ is good for at least one of $Y_1$ or $Y_2$.

The canonical model $X\subset\PP^{23}$ has degree $46$. We construct
$Y_1\colon Q_1(x,y)=0$ and $Y_2\colon Q_2(x,y)=0$ as follows.  For $Y_1$, a three-dimensional space of canonical sections with
fixed divisor of degree $29$ gives a birational plane model of
degree $17$. We pass to affine coordinates $(u,z)$ and find that $u$ has degree
$12$. We choose the pencil
\[
  x_1=\frac{z+4}{u+3},
  \qquad
  y_1=\frac{1}{u+3}.
\]
The map $x_1$ has degree $17$, and its pole divisor $D_1$
consists of unramified closed points of degrees $1,2,2,12$.
The primitive coordinate $y_1\in L(D_1)$ gives a monic equation
$Q_1(x_1,y_1)=0$ with
\[
  (\deg_x(Q_1),\deg_y(Q_1))=(12,17).
\]
For $Y_2$, we take $F=(u)_\infty$, of degree $12$ and consider the divisor
\[
  E=F+P+Q+A_2+A_3,
  \qquad \deg(E)=19,\qquad h^0(E)=3,
\]
where $P,Q$ are the rational CM points of discriminants $-19,-3$,
respectively, and $A_2,A_3$ are closed points of degrees $2,3$.
Choose a third generator $w$ so that
$L(E)=\langle 1,u,w\rangle$ gives a birational plane model of
degree $19$. We then take
\[
  x_2=\frac{w}{u+3},
  \qquad
  y_2=\frac{1}{u+3},
\]
whose pole divisor $D_2$ consists of unramified closed points of degrees $1,1,2,3,12$. A primitive coordinate $y_2\in L(D_2)$ gives a monic equation $Q_2(x_2,y_2)=0$ with
\[
  (\deg_x(Q_2),\deg_y(Q_2))=(12,19).
\]

\noindent\textbf{A unipatch for $\N=31$:} Starting from the canonical model $X\subset\PP^{27}$ of degree $54$, we found a pencil with base divisor of degree $38$, giving a map $x_0$ of degree $16$.  Its fibre over $x_0=\infty$ is supported on CM points of discriminants $-4,-51,-56,-100,-132,-379$.  Setting $x=1/(x_0-2)$ gives a pole divisor $D=P_3+P_{13}$, where $P_3$ is the cubic CM point of discriminant $-907$ and $P_{13}$ is a closed point of degree $13$. Taking a primitive coordinate $y\in L(3P_3+2P_{13})$, we get a monic equation with
\[
 (\deg_x Q,\deg_y Q)=(35,16).
\]
At $p=13$, all $21$ residue disks are good.

The equations and data for each of these curves are included in \cite{qcmod-xnsplus}.

\subsection{Quadratic Chabauty Algorithms}\label{subsec:improvements}
The quadratic Chabauty algorithm we used to compute $X_{\ns}^+(\N)(\Q)$ for
$\N\in \{19,23,29,31\}$ is essentially \cite[Algorithm~3.2]{BDMTV23}, and our
code~\cite{qcmod-xnsplus} is based on~\cite{QCMod}.
We briefly list the main steps of the algorithm and the main deviations of our code 
from~\cite{QCMod}. We refer to \cite{BDMTV23} 
and to the change logs at \cite{qcmod-xnsplus} for details.
\begin{enumerate}
  \item\label{Tp} Compute the matrix of Frobenius on 
  $\HdR^1(X_{\Q_p})\subset H^1_{\rig}(U_{\F_p})$ and use it to approximate
    the     Hecke operator $T_p$ $p$-adically using Eichler--Shimura.
  \item\label{Z} Find a nontrivial trace-zero endomorphism $Z=f(T_p)$ and
    the set $S_Z$ of values that the corresponding local height function $h_{\N}$ can
    take on $X(\Q_{\N})$.
  \item\label{Hodge} Compute the Hodge filtration of the filtered
    $\phi$-module $\mathscr{F}_Z$ associated to the mixed extension $A_Z(x)$
    and from it the matrix $\lambda_{\mathrm{Fil}}$ from~\cite[\S 3.2]{BDMTV23}
    (see~\cite[\S 4.5]{BDMTV19}).
  \item\label{Frob} Compute the  Frobenius structure of $\mathscr{F}_Z$
    and from it the matrix $\lambda_{\phi}$ from~\cite[\S 3.2]{BDMTV23}
    (see~\cite[\S 5.3]{BDMTV19}).
  \item\label{Global} Solve for the global height pairing and hence the extension of the
    function $h(x)$ to $X(\Q_p)$, using enough points $x\in X(\Q)$.
  \item\label{Roots} Expand the function $h-h_p$ from the above using
    \cite[Equation~(3.2)]{BDMTV23} and find all $x\in X(\Q_p)$ such that 
    $h(x)-h_p(x)\in S_Z$.
\end{enumerate}

We then repeat these steps for various\footnote{To be
precise, we use several choices of $Z$ in Step~\eqref{Global}, but
we refrain from giving details for the sake of simplicity.} independent trace-zero endomorphisms $Z$. It usually suffices
to use two independent $Z$ to find 
the rational points as the set of common solutions. 
By using additional endomorphisms, we obtain consistency checks.

The code employs various linear algebraic optimisations of the computation of the matrix of
Frobenius on $H^1$ as well as the Frobenius structure of $\mathscr{F}_Z$.
While these do not change the theory, they make a significant difference in
practice. 
We compute $S_Z$ for $\N = 19, 23$ using \S~\ref{subsec:local-ht-algo}; no algorithm for this
was given in~\cite{BDMTV23}. We can alternatively compute only $Z$ such
that $S_Z$ is trivial as in \S~\ref{S:AnnPol}, which we do for $\N = 29,31$.

The Hodge filtration is defined and computed globally and uses the expansion of
various functions at the places at infinity. 
The original algorithm for this from~\cite{BDMTV19,BDMTV23} worked over a
splitting field of these places; due to this, the Hodge filtration tended
to be the bottleneck for examples of high genus.
We use a variant of a more efficient version, proposed
in~\cite[\S2.4.5]{BBHJM25}, which works over the respective
residue fields. This significantly reduces the cost of computing the Hodge filtration.

Both~\cite{BDMTV19} and~\cite{BDMTV23} used that the operator $T_p$
generated the Hecke algebra. This was used only in Step~\eqref{Global}, since the
code in~\cite{QCMod} relies on a basis of $J(\Q)\otimes
\Q_p$ of the form $[x-b],T_p([x-b]),\ldots,T_p^{g-1}([x-b])$. We can bypass
this step and 
compute the height pairing from the lattice of all
$T_p$-equivariant symmetric bilinear pairings.

For $\N=29$, we did further work to optimise the setup of data needed for the height computations. For improving the speed of the mixed extension and parallel transport computations (for the local height at $p$), we precomputed a shared representation of the correspondences in  $H^1_{\mathrm{dR}}(X)^{\otimes 2}$. These computations repeatedly compute various bilinear expressions  $u^t Z_i v$,  where $Z_i$
is a matrix representing a correspondence and $u,v$ are vectors of length 48 of differentials or
power series. After these modifications, the remaining dominant costs of the algorithm are in the construction and evaluation of Frobenius structures on the mixed extensions and parallel transport. 

For $\N=31$, we built on the work for $\N=29$ and made two additional changes. We computed the Riemann--Roch spaces $L(kD)$, $k\le 3$, of the pole divisor $D$ of $x$ from $q$-expansions, replacing the computation via the plane model. This was used to compute the integral bases used in Tuitman's algorithm. We also reduced precision at an intermediate stage: while the Coleman data, Hecke correspondences, height algebra, and Hodge filtrations are computed from data known to precision $13^{40}$, the Frobenius structures, parallel transport, local heights, and roots of quadratic Chabauty functions are computed to precision $13^{15}$, with precision loss tracked at each stage.  
\subsection{Quadratic Chabauty for $X_{\ns}^+(\N)$ for
$\N\in\{19,23,29,31\}$}\label{subsec:main-thms} 

We denote by $X_1,\ldots,X_g$ the coordinates of the canonical model of
$X_{\mathrm{ns}}^+(\N)$, where $\N\in\{19,23,29,31\}$. To obtain suitable affine models, we find linear forms $L_0,L_1,L_2$ 
defining a linear projection
\[
  \pi\colon\mathbb P^{g-1}\dashrightarrow\mathbb P^2,\qquad
  P\longmapsto [L_0(P):L_1(P):L_2(P)]
\]
with centre $V(L_0,L_1,L_2)$. 
These forms restrict to canonical sections on the canonical model and
define a morphism from it to its image upon removing their base divisor.
We write this morphism as $[1:L_1/L_0:L_2/L_0]$ on the chart $L_0\ne 0$.

\subsubsection{Quadratic Chabauty for $X_{\ns}^+(19)$} 
\label{subsec:19}
For the model in \texttt{quintic\_unipatch\_p7.m}, the projection
is $[L_0:L_1:L_2]$, where
\[
\begin{aligned}
L_0&=X_1-X_4-X_5-X_6,\\
L_1&=-X_1+X_2+X_4+X_6+X_8,\\
L_2&=X_1+X_3+X_7.
\end{aligned}
\]
Set $a = L_1/L_0$ and $b=L_2/L_0$. Writing $D$ for the pole divisor of $x = a$, and letting $G_{19}$ and $R_{19}$ be the rational functions
\texttt{GonalBaseY} and \texttt{CoordinatesFromReference}, respectively,
in the model file, we have that $y\in L(3D)$ is given by $y=R_{19}(a,z)$ where  $z=G_{19}(a,b).$

We use 30 digits of $7$-adic precision and truncate series at $60$ terms. We run the algorithm described in \S~\ref{subsec:improvements} with five
Hecke correspondences and two rational points for fitting the height pairing. We withhold the four additional known rational points (aside from the fixed rational base point) from the height fitting, to check vanishing of all quadratic Chabauty equations. The common roots are computed to precision $7^{16}$ and give
precisely the seven known rational points.  The running time is approximately $2$ CPU minutes on an Apple M4.

\subsubsection{Quadratic Chabauty for $X_{\ns}^+(23)$} 
\label{subsec:23}

For \texttt{octic\_unipatch\_p37.m}, the initial projection
$[L_0:L_1:L_2]$ is given by
\[
\begin{aligned}
L_0={}&2X_3+3X_4-2X_5-2X_6+3X_7+4X_8+X_9+2X_{10}+2X_{11}+5X_{12}-3X_{13},\\
L_1={}&X_3+X_4-X_6+X_7+2X_8+X_{10}+X_{11}+2X_{12}-X_{13},\\
L_2={}&X_3-3X_8+X_9+2X_{10}-2X_{11}-3X_{13}.
\end{aligned}
\]
Let $a=L_1/L_0$ and $b=L_2/L_0$. This pencil has fixed divisor of
degree $16$ and moving degree $24-16=8$.  We move the fibre
$a=2$ to infinity by setting
\[
 z=b(3a^2-9a+3),\qquad
 x=\frac1{a-2}=\frac{L_0}{L_1-2L_0},\qquad
 y=R_{23}(x,x^4z),
\]
where $R_{23}$ is the  rational function
\texttt{CoordinatesFromShifted} in the model file. For the forms to satisfy $x=\widetilde L_1/\widetilde L_0$, we take
\[
 (\widetilde L_0,\widetilde L_1,\widetilde L_2)
 =(L_1-2L_0,L_0,L_2).
\]
The final coordinate $y$ is a primitive generator in $L(3D)$, where
$D$ is the degree-$8$ pole divisor of $x$.

We use 30 digits of 37-adic precision and truncate series at 60 terms. We run the algorithm described in \S~\ref{subsec:improvements} with seven Hecke
correspondences and two rational points for fitting the height pairing. We withhold the four additional known rational points from the height fitting, to check vanishing of all quadratic Chabauty equations. The common roots are computed  to precision $37^{20}$ and give
precisely the seven known rational CM points. The computation takes about $3$ CPU hours on an Apple M4.

\subsubsection{Quadratic Chabauty for $X_{\ns}^+(29)$} 
\label{subsec:29}
The charts $Y_1$ and $Y_2$ that we used are obtained from a degree-$17$ model.  The  initial canonical projection is determined by the following forms:
\[
\begin{aligned}
L_0={}&-X_1+X_2-X_5+X_9-X_{10}-X_{11}+X_{12}-X_{13}-X_{14}-X_{19}+X_{21}+X_{23},\\
L_1={}&-4X_2+X_3+4X_4-12X_5-3X_6-2X_7+6X_8+X_9-3X_{10}\\
      &-3X_{12}-X_{13}-6X_{14}-X_{15}+4X_{16}+2X_{18}-X_{19}-2X_{20}+X_{21}+3X_{23},\\
L_2={}&4X_1+3X_2+3X_3-X_4-X_6-2X_8+X_{10}+4X_{11}-4X_{13}\\
      &+3X_{14}-2X_{15}-5X_{16}-2X_{17}+4X_{19}+X_{21}-3X_{22}+3X_{23}+2X_{24}.
\end{aligned}
\]
The coordinates used for the model search are
\[
 u=\frac{L_1-L_0}{-L_0},\qquad
 z=\frac{L_2-L_1+2L_0}{-L_0}.
\]

For $Y_1$ (labelled as model \texttt{C17m3m4} in our code), the coordinates are then
\[
 x=\frac{z+4}{u+3}
   =\frac{2L_0+L_1-L_2}{4L_0-L_1},\qquad
 y=\frac1{u+3}=\frac{L_0}{4L_0-L_1}.
\]
In particular, this chart is described by the three linear forms:
\[
 [1:x:y]=[4L_0-L_1:\,2L_0+L_1-L_2:\,L_0].
\]
For $Y_2$ (denoted \texttt{G19} in our code), set $w=R_{29}(u,z)$ for the
Riemann--Roch generator given by quotient $\texttt{NC}/\texttt{DC}$  in
\texttt{G19b\_source\_and\_map.m}. Its coordinates are
\[
 x=\frac{w}{u+3},\qquad y=\frac1{u+3}.
\]

At $p=13$, the charts $Y_1$ and $Y_2$ have $14$ and $16$ good residue disks,
respectively (with $10$ in common), and together they cover all $20$ residue disks of $X_{\ns}^+(29)(\Q_{13})$. For both charts, we used 40 digits of 13-adic precision and truncated series at 80 terms. On $Y_1$, 
the good residue disks contain the seven rational points $P_{\Delta}$ with
$\Delta\neq -12$. On $Y_2$, the good residue disks contain the five rational points with
$\Delta\in\{-11,-12,-27,-43,-163\}$.
 We used annihilating polynomials for the local height contribution at $\ell = 29$: we found polynomials $q_i(t)$ such that the
correspondences  $q_i(T_{13})$ have zero local
height away from $13$. As described in Example~\ref{E:N29},  this produced
$15$ independent correspondences.   On $Y_1$, we solve for the height
pairing using five correspondences and the remaining six known rational
points. On $Y_2$, we solve for the height pairing using seven correspondences and the remaining four rational points. For each patch, we used one additional withheld correspondence to check that the quadratic Chabauty function vanished at the rational points. 

The quadratic Chabauty functions are computed to precision $13^{26}$ on $Y_1$ and
$13^{25}$ on $Y_2$. On each chart, their common zeros in the good residue disks are exactly the rational CM points. As each residue disk of $X_{\ns}^+(29)(\Q_{13})$ is good for at least one chart, the rational points of $X_{\ns}^+(29)$ are precisely the eight rational CM points $P_{\Delta}$.  We carried out the computations on a 2.2\,GHz Intel Xeon Linux
server with 256\,GB of RAM. This took about 92 CPU hours on \texttt{C17m3m4} and
169 CPU hours on \texttt{G19}. 

\subsubsection{Quadratic Chabauty for $X_{\ns}^+(31)$} 
\label{subsec:31} 
We used the unipatch of \S~\ref{subsec:planar-models}, denoted \texttt{U35} in our code. Using the coordinates $\{X_i\}$ of the canonical model in  \texttt{Xns31\_canonical.m}, let
\[
\begin{aligned}
L_0={}&-4X_1+X_2+2X_3-X_4-2X_5-X_6+2X_7+X_9-X_{10}-X_{12}+X_{13}-X_{14}\\
      &-2X_{15}-X_{16}+X_{17}+X_{18}-2X_{19}-X_{23}-X_{24}-X_{25}+X_{26}-4X_{27},\\
L_1={}&X_1-X_3-X_7+X_{10}+X_{15}+X_{19}+X_{20}+X_{23}-X_{26}+X_{27}.
\end{aligned}
\]
Then $x=L_1/L_0$, and the degree-$16$ map of \S~\ref{subsec:planar-models} is $x_0=(L_0+2L_1)/L_1$. The second coordinate is $y=\sum_{i=1}^{16}c_i(x)\,b_i$, where $b_1,\ldots,b_{16}$ is the integral basis described in \S~\ref{subsec:improvements}, and the polynomials $c_i$ are \texttt{AlgebraYCoordinates}, both in \texttt{algebra.m}.

At $p=13$, all $21$ residue disks of $X_{\ns}^+(31)(\Q_{13})$ are good. We set $P_{-4}=(0,235)$ as our base point and used the annihilating correspondences $Z_i=q_i(T_{13})$, $i\le 5$, of Example~\ref{E:N31}. We solved for the height pairing using the correspondences $Z_1,\ldots,Z_4$ and the seven remaining known rational points. We then used $Z_5$ as a consistency check that its quadratic Chabauty function vanishes at all known rational points.

As described in \S~\ref{subsec:improvements}, we used $40$ digits of $13$-adic precision for the Coleman data, the Hecke correspondences and the Hodge filtrations and lowered our working precision to $15$ digits from the computation of Frobenius structures onwards. We also truncated series at $100$ terms. The quadratic Chabauty functions are correct to precision $13^{9}$ and their common zeros in the $21$ residue disks, computed to precision at least $13^{6}$, are exactly the eight rational CM points.  Since every residue disk is good, the rational points of $X_{\ns}^+(31)$ are precisely the eight rational CM points $P_{\Delta}$. These computations were carried out on the same server as for $\N=29$ and took about $150$ CPU hours.

Together with the results of  \S\S~\ref{subsec:19}, \ref{subsec:23}, and \ref{subsec:29}, this completes the proof of Theorem~\ref{thm:main-rational-points}.

{\fontsize{8}{9}\selectfont
\setlength{\parskip}{0pt}
\newcommand{\etalchar}[1]{$^{#1}$}
}

\end{document}